\documentclass{amsart}

\usepackage[table,xcdraw]{xcolor}
\usepackage{amssymb}
\usepackage{amsmath}
\usepackage{amsfonts}
\usepackage{amsxtra}
\usepackage{amsthm}
\usepackage{tikz}
\usepackage{tikz-cd}
\usepackage{float}
\usepackage{booktabs}
\usepackage{color}
\usepackage{xcolor}
\usepackage{graphicx}
\usepackage{paralist}
\usepackage{venndiagram}
\usetikzlibrary{positioning,shapes,fit,arrows}
\usepackage{multirow}
\usepackage{multicol}
\usepackage{hyperref}
\usepackage{mathrsfs}
\usepackage{bbm}

\newtheorem{theorem}{Theorem}[section]
\newtheorem{proposition}[theorem]{Proposition}
\newtheorem{corollary}[theorem]{Corollary}
\newtheorem{lemma}[theorem]{Lemma}

\theoremstyle{definition}
\newtheorem{definition}[theorem]{Definition}
\newtheorem{exmp}[theorem]{Example}
\newtheorem{remark}[theorem]{Remark}
\newtheorem{question}[theorem]{Question}

\newcommand{\abf}{\mathbf{a}}
\newcommand{\h}[1]{\-\mbox{-#1}}

\DeclareMathOperator{\sgn}{sgn}

\newcommand{\inv}{^{-1}}
\newcommand{\commonmeadowprop}[1]{\((\mathrm{M}_{#1})\)}
\newcommand{\premeadowprop}[1]{\((\mathrm{P}_{#1})\)}

\DeclareMathOperator{\adj}{adj}
\DeclareMathOperator{\Alt}{Alt}
\DeclareMathOperator{\Sym}{Sym}

\usepackage{xcolor}

\title{Matrices over common meadows}
\author{João Dias, Bruno Dinis, Pedro Macias Marques, Jacinto Rebelo}
\date{}

\address[João Dias]{Departamento de Matem\'{a}tica, Escola de Ci\^{e}ncias e Tecnologia, Centro de Investiga\c{c}\~{a}o em Matem\'{a}tica e Aplica\c{c}\~{o}es (CIMA), Universidade de \'{E}vora}
\email{joao.miguel.dias@uevora.pt}

\address[Bruno Dinis]{Departamento de Matem\'{a}tica, Escola de Ci\^{e}ncias e Tecnologia, Centro de Investiga\c{c}\~{a}o em Matem\'{a}tica e Aplica\c{c}\~{o}es (CIMA), Universidade de \'{E}vora}
\email{bruno.dinis@uevora.pt}

\address[Pedro Macias Marques]{Departamento de Matem\'{a}tica, Escola de Ci\^{e}ncias e Tecnologia, Centro de Investiga\c{c}\~{a}o em Matem\'{a}tica e Aplica\c{c}\~{o}es (CIMA), Universidade de \'{E}vora}
\email{pmm@uevora.pt}

\address[Jacinto Rebelo]{Departamento de Matem\'{a}tica, Faculdade de Ci\^{e}ncias, Universidade de Lisboa} \email{jacinto.rebelo@outlook.fr} 



\begin{document}

\begin{abstract}
Common meadows are commutative and associative structures with two operations (addition and multiplication) with additive and multiplicative identities and for which inverses are total. The inverse of zero in a common meadow is an error term $\abf$ which is absorbent for both operations. We consider sets of matrices over a common meadow $M$ and study their properties, comparing them to the usual properties of matrices over a field. 
We show that many of these properties are either the same or tame adaptations where some additional ``error terms" may appear.
\end{abstract}

\maketitle

\section{Introduction}

Originally introduced by Bergstra and Tucker \cite{Bergstra2006}, \emph{meadows} are algebraic structures with two operations, addition and multiplication, where both operations have inverses, which are total. So, in particular, in these structures it makes sense to divide by zero. 

The study of the algebraic properties of common meadows has gained some attention lately due to recently discovered connections with ring theory and with nonstandard analysis \cite{Dinis_Bottazzi,Dias_Dinis23,Dias_Dinis24,Dias_Dinis_Art,DDM26} (see also \cite{Bergstra_Tucker_2024, bergstra2024ringscommondivisioncommon} for other recent developments).

We will focus on \emph{common meadows}, introduced by Bergstra and Ponse \cite{Bergstra2015}.  
In common meadows, the inverse of zero is an element, denoted $\abf$ (or sometimes $\bot$), which is absorbent for both operations, i.e.\ such that 
\[
x+ \abf=\abf+x=x \cdot \abf=\abf\cdot x=\abf,
\]
for every element $x$ in the common meadow. 

Our main reason to focus on common meadows is that they can be seen, on the one hand, as disjoint unions of rings, as shown in \cite{Dias_Dinis23}, and on the other hand as a generalization of fields.
This begs the question: which properties of rings or fields may be adapted to common meadows?

In this paper, we consider sets of matrices over a common meadow $M$ and study their properties, comparing them to the usual properties of matrices over a field. 
We show that many of these properties are either the same or tame adaptations where some additional ``error terms" may appear. However, the proofs are often subtle and require careful handling of these ``error terms". We call them \emph{zero-terms}, since they are terms of the form $0\cdot x$, which are not necessarily equal to zero in common meadows. We pay some attention to matrices with zero-terms in order to understand how these ``errors'' propagate.

Some care is needed when dealing with matrices over a common meadow $M$. Let us mention two examples. First, as shown in  Section~\ref{S:Operations}, matrix multiplication does not have, in general, an identity element. Second, as shown in Section~\ref{S:Elementary}, elementary transformations do not behave exactly as they do in the case of matrices over a field. Nevertheless, there exists a matrix that enjoys many of the properties of an inverse in the context of matrices over a field (Section~\ref{S:Inverses}). Moreover, the notion of determinant is still well defined and shares many of the properties of the classical determinant, although some require slight modifications (Section~\ref{S:Determinants}). 
In Section~\ref{S:Algebraicstructure} we give some remarks on the algebraic structure of the set of all matrices of order $n$ over a common meadow $M$.

This work is intended as a preliminary study of matrices over a common meadow. Many questions remain open and call for further investigation. 
Let us mention only two examples. 
\begin{question}
Can the notion of determinant for matrices over a common meadow be given some geometrical meaning?
\end{question}
Furthermore, it is possible to express different kinds of linear dependence or independence, which are related with solving systems of linear equations over a common meadow \cite{DDJM}. 
However, these are not trivial since linear equations over a common meadow may have no solution or, in some cases, more than one solution. This brings us to the next question.

\begin{question}
What is the best way to define linear dependence and what properties can still be related with the usual notion of linear dependence for vector spaces over a field? More generally, what properties of vector spaces over a field are still valid for vector spaces over a common meadow? And which ones are ``tame" adaptations?
\end{question}

\section{Preliminaries}

We recall the definitions of pre\h{meadow}, pre\h{meadow} with $\abf$, and common meadow, and some of their properties. We refer to \cite{Dias_Dinis23} for more details.
\begin{definition}
\label{D:Premeadow} 
A \emph{pre\h{meadow}} is a set $P$, with two distinct elements denoted $0_P$ and $1_P$ (or simply $0$ and $1$ when $P$ is understood), and endowed with binary operations $+$ and $\cdot$, and a unary operation $-$ satisfying the following properties, for all $x,y,z \in M$,
\begin{multicols}{2}
\begin{enumerate}
\item[\premeadowprop{1}] $(x+y)+z=x+(y+z) $
\item[\premeadowprop{2}] $x+y=y+x $ 
\item[\premeadowprop{3}]  $x+0=x$ 
\item[\premeadowprop{4}] $x+ (-x)=0 \cdot x$
\item[\premeadowprop{5}] $(x \cdot y) \cdot z=x \cdot (y \cdot z)$ 
\item[\premeadowprop{6}]  $x \cdot y=y \cdot x $
\item[\premeadowprop{7}] $1 \cdot x=x$
\item[\premeadowprop{8}] $x \cdot (y+z)= x \cdot y + x \cdot z$
\item[\premeadowprop{9}] $-(-x)=x$
\item[\premeadowprop{10}]$0\cdot (x+y)=0\cdot x \cdot y$ 
\end{enumerate}
\end{multicols}
\end{definition}

In a pre\h{meadow} \(P\), the element \(0_P\) does not enjoy the usual absorbent property of the zero of a ring, so \({0 \cdot x}\) is not necessarily equal to \(0\).

Since the multiples of \(0_P\) play an important role in meadows, and in matrices over meadows, we give them a name.

\begin{definition}
\label{D:ringsinameadow}
Let $P$ be a pre\h{meadow}. We call an element of the set
\[
0 \cdot P = \{0 \cdot x \mid x \in P\}
\]
a \emph{zero\h{term}} of \(P\). Given a zero\h{term} ${z\in0\cdot P}$, we denote by $P_z$ the set
\[
P_z=\{x\in P \mid 0\cdot x=z\}.
\]
\end{definition}

\begin{definition}
A pre\h{meadow} $P$ is said to be a \emph{pre\h{meadow} with \(\abf\)} if there exists a unique element \(\abf\) in \(0\cdot P\)  such that \({|P_\abf|=1}\) and \({x+\abf=\abf}\), for all \({x\in P}\).
\end{definition}

\begin{definition}\label{D:Meadow}
A \emph{common meadow} \(M\) is a pre\h{meadow} with $\abf$ equipped with a unary operation  \({(\cdot)\inv: M \to M}\)  satisfying, for all $x,y \in M$,
\begin{multicols}{2}
\begin{enumerate}
\item[\commonmeadowprop{1}] $x \cdot x^{-1}=1 + 0 \cdot x^{-1}$
\item[\commonmeadowprop{2}]$(x \cdot y)^{-1} = x^{-1} \cdot y^{-1}$
\item[\commonmeadowprop{3}] $(1 + 0 \cdot x)^{-1} = 1 + 0 \cdot x $
\item[\commonmeadowprop{4}] $ 0^{-1}=\abf$
\end{enumerate}
\end{multicols}
\end{definition}

One of the simplest examples of common meadows is obtained by adding an element to a ring. 
Given a commutative ring \(R\) with identity, 
one can always construct the common meadow \({M:=R \sqcup \{\abf\}}\), with addition and multiplication defined as in the ring, when both elements are in \(R\), and equal to \(\abf\), otherwise. 
We call such a meadow a \emph{ring with $\abf$}. When \(R\) is a field we term the meadow \(M\) a \emph{field with $\abf$}.

The following properties follow immediately from \cite[Proposition~2.2.1]{Bergstra2015}.
\begin{proposition}
\label{P:calc}
Let $M$ be a common meadow. For any \({x,y \in M}\) we have
\begin{enumerate}
\item \(0 \cdot (x \cdot x) = 0 \cdot x \) 
\item \({0 \cdot xy = 0 \cdot x + 0 \cdot y}\)
\item \({0 \cdot x + xy = xy}\)
\end{enumerate}
\end{proposition}

The following result states that $P_z$ is a ring with zero $z \in 0 \cdot M$ and identity ${1+z}$.

\begin{theorem}[{\cite[Theorem~2.5]{Dias_Dinis23}}]
\label{T:union}
Every pre\h{meadow} $P$ is a disjoint union of unital commutative rings or multiple copies of the zero ring, of the form \(P_z\), as in Definition~\ref{D:ringsinameadow},
with zero $z$ and unit $1+z$, where $z\in 0\cdot P$. 
\end{theorem}

Thanks to Proposition~\ref{P:calc} (1), we see that any zero\h{term}  \({z \in 0 \cdot P}\) is idempotent with respect to both addition and multiplication: since \({z = 0 \cdot x}\) for some \({x \in P}\), we get 
\[
{z \cdot z = 0 \cdot x \cdot 0 \cdot x = 0 \cdot 0 \cdot x \cdot x = 0 \cdot x = z},
\]
and 
\[
{z+z = 0 \cdot x + 0 \cdot x = 0 \cdot x \cdot x = z}.
\]
We define the usual partial order in idempotent semigroups on the zero terms of a pre\h{meadow} \(P\), with respect to multiplication, as follows.

\begin{definition}
Let $P$ be a pre\h{meadow}. We define a partial order on $0\cdot P$ by 
\[
z \le z' \quad \text{if and only if} \quad z \cdot z' = z.
\] 
\end{definition}

The following result shows that the partial order also holds for addition, and
will be useful in Proposition~\ref{P:zero adjoint}.

\begin{lemma}\label{L:order}
Let $M$ be a common meadow and let $z, w\in 0 \cdot M$. If $z+w=z$, then $z \leq w$.
\end{lemma}

\begin{proof}
Since $z, w\in 0 \cdot M$, we have that $z=0 \cdot z$, $w=0\cdot w$, and then $z\cdot w=0 \cdot (z \cdot w)$. Then $z+w=0 \cdot z + 0 \cdot w=0 \cdot(z+w)=0 \cdot (z\cdot w)=zw$. Hence $z \leq w$.
\end{proof}

\section{Matrices and meadows}

In this section we consider matrices over a common meadow, and study some basic properties, which emphasize some differences with matrices over a field.  We adopt the usual definition of a matrix, but where the entries are now in a common meadow $M$.

\begin{definition}
Let \(M\) be a common meadow and let \(m\) and \(n\) be positive integers. An \emph{$m\times n$ matrix over $M$} is a function $A:\{1,\cdots,m\}\times\{1,\cdots,n\}\to M$.
\end{definition}

We will use the usual notions of \emph{transpose}, \emph{lower triangular}, \emph{upper triangular} and \emph{diagonal} matrices. 
We will also introduce generalized (lower and upper) triangular and diagonal matrices where ``zeros" are replaced by \emph{zero\h{terms}} (see Definitions \ref{D:ringsinameadow} and \ref{D:Generalized}).

Let us start with a couple of motivating examples.
\begin{exmp}
\label{E:InvMatrices}
Let $\bigl(\mathcal{M}_n(\mathbb{K}),+, \times, \cdot, \inv\bigr)$ denote the set of square matrices of order $n$ over a field $\mathbb{K}$, endowed with the usual operations of addition $+$, multiplication $\times$, scalar multiplication $\cdot$, and inverse $\inv$ (restricted to matrices with non\h{zero} determinant). 
By adding a new element $\abf$ to $\mathcal{M}_n(\mathbb{K})$ we can make all these operations become total by defining, for any $A \in \mathcal{M}_n(\mathbb{K})$ and $\lambda \in \mathbb{K}$,
\begin{multicols}{2}
\begin{itemize}
\item $A+ \abf=\abf+A=\abf$
\item $A \times \abf=\abf \times A=\abf$
\item $\lambda \cdot \abf =\abf$ 
\item \(\abf\inv = \abf\).
\item \(\abf + \abf = \abf \times \abf = \abf\inv = \abf\). 
\end{itemize}
\end{multicols}
\noindent
and by postulating that if $\det(A)=0$, then $A\inv=\abf$.  In this way, we obtain a non\h{commutative} meadow (also called \emph{skew common meadow} \cite{Dias25}) corresponding to the following directed lattice (see \cite[Section~3]{Dias_Dinis23})
\[\begin{tikzcd}
	{\mathcal{M}(\mathbb{K})} \\
	{\{\abf\}}
	\arrow[from=1-1, to=2-1]
\end{tikzcd}\] 
\end{exmp}

Note that in the structure presented in Example~\ref{E:InvMatrices}, the determinant of $\abf$ is not defined. There are at least two ways to overcome this limitation. The first way is by adding a scalar $\abf_{\mathbb{K}}$ to the field \(\mathbb{K}\)  such that $\lambda \cdot \abf_{\mathbb{K}}=\abf_{\mathbb{K}}$, for all $\lambda \in \mathbb{K}$, and postulating that $\det(\abf)=\abf_{\mathbb{K}}$.

The second way is actually the main motivation for the structures studied in the following sections of this paper. In a nutshell, instead of considering matrices over a field, we consider matrices over a common meadow  and then calculate the determinant in the usual way (see Section~\ref{S:Determinants}). Let us start with a basic example.

\begin{exmp}
\label{E:Basic}
Let $\mathbb{K}$ be a field and $\mathbb{M}$ be the common meadow defined by the following field with \(\abf\)
\[\begin{tikzcd}
	{\mathbb{K}} \\
	\{\abf\}
	\arrow[from=1-1, to=2-1]
\end{tikzcd}\]
Let $\mathcal{M}_n(\mathbb{M})$ denote the set of square matrices of order $n$ over $\mathbb{M}$ endowed with the usual operations. 
For example, for $n=2$, we have
\begin{align*}
&
\begin{pmatrix}
1 & \abf \\
0 & 1 
\end{pmatrix} + \begin{pmatrix}
0 & 1 \\
\abf & 0 
\end{pmatrix} =\begin{pmatrix}
1 & \abf \\
\abf & 1 
\end{pmatrix}, 
&&&&   
0\cdot 
\begin{pmatrix}
1 & \abf \\
0 & 1 
\end{pmatrix} = \begin{pmatrix}
0 & \abf \\
0 & 0 
\end{pmatrix},
\\
&
\abf \cdot  
\begin{pmatrix}
1 & \abf \\
0 & 1 
\end{pmatrix}=
\begin{pmatrix}
\abf & \abf \\
\abf & \abf 
\end{pmatrix}, 
&&
\text{and}
&&
\begin{pmatrix}
1 & \abf \\
0 & 1 
\end{pmatrix} \times \begin{pmatrix}
0 & 1 \\
\abf & 0 
\end{pmatrix} =\begin{pmatrix}
\abf & \abf \\
\abf & 0 
\end{pmatrix} .
\end{align*}

\end{exmp}

In the remainder of this paper we consider a generalization of Example~\ref{E:Basic} by working with matrices over a given common meadow and operations over this set. 
From now on, let $M$ be a common meadow. 

\subsection{Operations over matrices}\label{S:Operations}
Matrices over $M$, as well as operations defined on the set of all matrices over $M$, are as usual, but we will write them anyway for the sake of completeness. 

Let $A$ be a matrix over $M$. We will often write $A_{ij}$ instead of $A(i,j)$. We will denote the set of \({m \times n}\) matrices over \(M\) by \({\mathcal{M}_{m \times n}(M)}\). When \(m = n\), we may write \({\mathcal{M}_{n}(M)}\) instead of \({\mathcal{M}_{n \times n}(M)}\).

\begin{definition}
\label{D:Matrix_operations}
Let $A$ and $B$ be matrices over $M$. We define the following operations:
\begin{itemize}
\item If $A$ and $B$ are both $m\times n$ matrices, then their \emph{sum} is defined by
\[
(A+B)_{ij}:=A_{ij}+B_{ij}
\]
\item If $A$ is an $m\times n$ matrix and $B$ is an $n\times p$ matrix, then their \emph{product} is the \(m \times p\) matrix defined by
\[
(A\times B)_{ij}:=\sum_{t=1}^nA_{it}\cdot B_{tj}.
\]
\item If $A$ is an $m\times n$ matrix and $\lambda\in M$, then the \emph{scalar product} is defined by
\[
(\lambda\cdot A)_{ij} := \lambda \cdot A_{ij}
\]
\end{itemize}
\end{definition}

To ease notation we sometimes write $AB$ instead of $A \times B$ to denote the product of the matrices $A$ and $B$ and $\lambda A$ instead of $\lambda \cdot A$ for the scalar product. 

Even though the operations are defined as usual, the existence of an additive inverse is not always guaranteed, as the next result shows. 
Recall from Definition~\ref{D:ringsinameadow} that  \(M_0={\{x \in M \mid 0 \cdot x = 0\}}\).

\begin{proposition}
Addition of \({m \times n}\) matrices over \(M\) is commutative and associative, and has a neutral element, the matrix \(0_{m \times n}\), whose entries are all zero. A matrix \(A\) admits an additive inverse if and only if all its entries belong to \(M_0\).

\end{proposition}

\begin{proof}
Associativity, commutativity and the fact that \(0_{m \times n}\) is neutral are immediate consequences of the axioms of common meadow. 

To check the last statement, let \(A\) be an \({m \times n}\) matrix such that, for all \(i\) and \(j\), we have \({A_{ij} \in M_0}\). 
Then the matrix \(-A\) whose entries are given by \({(-A)_{ij}=-A_{ij}}\) satisfies \({A + (-A) = 0_{m \times n}}\). 

For the converse, let \(A\) be any matrix, and suppose there is a matrix \(A'\) such that \({A + A' = 0_{m \times n}}\). Then, for each \(i\) and \(j\),
we have \({A_{ij}+A'_{ij}=0}\), which implies \({0 \cdot (A_{ij}+A'_{ij})=0}\), and by \cite[Proposition~2.3.1~(ce5)]{Bergstra2015}  
both \(A_{ij}\) and \(A'_{ij}\) must belong to \(M_0\). Since \(M_0\) is a ring (see Theorem~\ref{T:union}), we get \({A'_{ij}=-A_{ij}}\).
\end{proof}

Multiplication of matrices over $M$, when defined, is also clearly associative. However, over common meadows, the usual zero and identity  matrices no longer behave as in the case of  matrices over rings, since some extra \emph{zero\h terms}, i.e.\ terms of the form $0 \cdot x$, appear. 

In the case of \({2 \times 2}\) matrices, when we multiply by the usual zero matrix, we get
$$
 \begin{pmatrix}
0 & 0 \\
0 & 0 
\end{pmatrix}\begin{pmatrix}
x & y \\
z & w 
\end{pmatrix} = 0 \cdot\begin{pmatrix}
x+z & y+w \\
x+z& y+w
\end{pmatrix} 
$$
and, on the other hand,
$$
 \begin{pmatrix}
x & y \\
z & w 
\end{pmatrix}\begin{pmatrix}
0 & 0 \\
0 & 0
\end{pmatrix} =0 \cdot\begin{pmatrix}
x+y & x+y \\
z+w & z+w
\end{pmatrix} 
$$
If we multiply on both sides we actually obtain, on each entry, the zero-term that contains all the entries on the original matrix
\begin{equation}\label{E:multiplymatrixbyzeros}
 \begin{pmatrix}
0 & 0 \\
0 & 0
\end{pmatrix}\begin{pmatrix}
x & y \\
z & w 
\end{pmatrix}\begin{pmatrix}
0 & 0 \\
0 & 0
\end{pmatrix} =0\cdot\begin{pmatrix}
x+y+z+w & x+y+z+w \\
x+y+z+w & x+y+z+w
\end{pmatrix} 
\end{equation}

In the case of multiplying by the usual identity matrix we have
$$
\begin{pmatrix}
1 & 0 \\
0 & 1 
\end{pmatrix}\begin{pmatrix}
x & y \\
z & w 
\end{pmatrix} =\begin{pmatrix}
x & y \\
z & w 
\end{pmatrix} +0\cdot \begin{pmatrix}
z & w \\
x & y 
\end{pmatrix} 
$$

$$
 \begin{pmatrix}
x & y \\
z & w 
\end{pmatrix}\begin{pmatrix}
1 & 0 \\
0 & 1 
\end{pmatrix} =\begin{pmatrix}
x & y \\
z & w 
\end{pmatrix} +0\cdot \begin{pmatrix}
y & x \\
w & z 
\end{pmatrix} 
$$

Moreover, there is no matrix that fills the role of a left or right neutral element for multiplication, as shown in the next proposition.

\begin{proposition}\label{P:No_id}
Let \(m\) and \(n\) be positive integers. 
There is no matrix \({E \in {\mathcal{M}_{m}(M)}}\)
such that ${E A =A}$,  for every matrix \({A \in {\mathcal{M}_{m \times n}(M)}}\). 
Analogously, there is no matrix \({F \in {\mathcal{M}_{n}(M)}}\)
such that ${A F=A}$,  for every matrix  \({A \in {\mathcal{M}_{m \times n}(M)}}\). 
In particular, the set of square matrices over $M$ has no neutral element.
\end{proposition}

\begin{proof}
We can look at the case when \({m=n=2}\), which can easily be generalized to any \({m \times n}\). Suppose the matrix 
\(
\bigl(
\begin{smallmatrix}
e & f \\
g & h
\end{smallmatrix}
\bigr)
\) 
is a left neutral element for multiplication. 
The equalities
\[
\begin{pmatrix}
e & f \\
g & h
\end{pmatrix}
\begin{pmatrix}
1 & 0 \\
0 & 0
\end{pmatrix}
=
\begin{pmatrix}
1 & 0 \\
0 & 0
\end{pmatrix}
\quad
\text{and}
\quad
\begin{pmatrix}
e & f \\
g & h
\end{pmatrix}
\begin{pmatrix}
0 & 0 \\
0 & 1
\end{pmatrix}
=
\begin{pmatrix}
0 & 0 \\
0 & 1
\end{pmatrix}
\]
imply
\[
\begin{pmatrix}
e+0f & 0ef \\
g+0h & 0gh
\end{pmatrix}
=
\begin{pmatrix}
1 & 0 \\
0 & 0
\end{pmatrix}
\quad
\text{and}
\quad
\begin{pmatrix}
0ef & 0e+f \\
0gh & 0g+h
\end{pmatrix}
=
\begin{pmatrix}
0 & 0 \\
0 & 1
\end{pmatrix}.
\]
Since for any \({x,y \in M}\), \({0xy=0}\) if and only if \({0x=0y=0}\) \cite[Proposition~2.3.1]{Bergstra2015}, we have 
\[
{0e=0f=0g=0h=0},
\] 
and therefore \({e=h=1}\) and \({f=g=0}\). 
But we have seen above that if \(M\) has an element \(x\) such that \({0\cdot x \ne 0}\), the matrix 
\(
\bigl(
\begin{smallmatrix}
1 & 0 \\
0 & 1
\end{smallmatrix}
\bigr)
\) 
is not neutral. 
Since \(\abf\) is such an element, multiplication of square matrices of order \(n\) over a common meadow does not have a left neutral element.
The right neutral case is analogous.
\end{proof}

\begin{proposition}\label{P:AlambdaB}
Let $A,B$ be matrices over $M$ be such that the product $A \times B$ is defined and let $\lambda \in M$. Then
$$A (\lambda  B)=\lambda (A  B).$$
\end{proposition}
\begin{proof} 
The proof is the same as for matrices over a field, so we omit it.
\end{proof}

\begin{remark}
By Theorem~\ref{T:union}, a common meadow \(M\) is the disjoint union of the unitary commutative rings \(M_z\), for \({z \in 0 \cdot M}\).
Let the identity matrix \(I_n\) be, as usual, the square matrix of order \({n}\) whose entries are \(1\) if they lie on the diagonal and \(0\) otherwise. 
Fixing a zero\h{term} \({z \in 0 \cdot M}\), if \(A\) is an \({m \times n}\) matrix whose entries all belong to \(M_z\) then indeed
\[
I_mA=A=AI_n.
\]
\end{remark}

\begin{definition}\label{D:N(A)}
Let $A$ be an \({m \times n}\) matrix over $M$. We define the \emph{zero\h{term} of} $A$ as
\[
\mathcal{Z}(A)=0 \cdot\prod_{i=1}^m\prod_{j=1}^nA_{ij}.
\]
\end{definition}

\begin{remark}
Let $A$ be an \({m \times n}\) matrix over $M$. 
Letting $0_{k}$ denote the $k \times k$ matrix with all entries equal to zero, since $0\cdot(x+y)=0\cdot x\cdot y$ by \premeadowprop{10} in Definition~\ref{D:Premeadow}, we have for all $i,j$
\[
(0_{m}\cdot A\cdot 0_{n})_{ij}=\mathcal{Z}(A).
\]
(Compare with Equation~\eqref{E:multiplymatrixbyzeros} and Proposition~\ref{P:Detequallines}.)
\end{remark}

\begin{lemma}
\label{L:zero poly}
Let \(A\) be an \({n \times m}\) matrix over $M$. Let \({J_1, \ldots, J_s}\) be a family of non\h{empty} subsets of \({\{1, \ldots, n\} \times \{1, \ldots, m\}}\), and let \(p_{ijk}\) be a family of positive integers indexed by \(\{(i,j,k):1 \le k \le s, (i,j) \in J_k\}\). 

Then
\[
0\cdot \sum_{k=1}^s \ \prod_{(i,j) \in J_k} a_{ij}^{p_{ijk}} \geq \mathcal{Z}(A).
\]
\end{lemma}
\begin{proof}
Let 
\[
g = \sum_{k=1}^s \ \prod_{(i,j) \in J_k} a_{ij}^{p_{ijk}}.
\]
By \premeadowprop{10} from Definition~\ref{D:Premeadow} and the fact that \({0 \cdot a_{ij}^k = 0 \cdot a_{ij}}\), for every positive integer \(k\), we have that
\[
0 \cdot g = 0 \cdot\sum_{k=1}^s \ \prod_{(i,j) \in J_k} a_{ij}^{p_{ijk}} = 0 \cdot \prod_{k=1}^s \ \prod_{(i,j) \in J_k} a_{ij}^{p_{ijk}}
\]
The latter product can be reduced to the product of the entries of $A$. Thus, letting  $J = \bigcup_{k=1}^s J_k$,
\[
0\cdot g=0\cdot\prod_{(i,j) \in J} a_{ij}.
\]
Clearly, if the product contains all the entries of $A$, then \({0\cdot g = \mathcal{Z}(A)}\). Otherwise, \({0 \cdot g \geq \mathcal{Z}(A)}\).
\end{proof}

Since transposing does not involve operating with the elements of the matrix, all the usual properties of the transpose matrix hold for matrices over common meadows. However not all properties of common meadows hold for matrices over a common meadow, as explained in the following remark.

\begin{remark}
By Proposition~\ref{P:calc} we have that $0\cdot xy=0\cdot x+ 0 \cdot y$, for every $x,y \in M$. However, this property is not true for matrices over a common meadow. 
Take $A=\left(\begin{matrix} \abf & 0\\ 0 & 0 \end{matrix} \right)$ and $B=\left(\begin{matrix} 1 & 0\\ 0 & 1 \end{matrix} \right)$. Then
\begin{align*}
0_n AB=\left(\begin{matrix} 0 & 0\\ 0 & 0 \end{matrix} \right)\left(\begin{matrix} \abf & 0\\ 0 & 0 \end{matrix} \right)\left(\begin{matrix} 1 & 0\\ 0 & 1 \end{matrix} \right)=  \left(\begin{matrix} \abf & \abf\\ \abf & \abf \end{matrix} \right),
\end{align*}
while
\begin{align*}
0_n A+0_n B=\left(\begin{matrix} 0 & 0\\ 0 & 0 \end{matrix} \right)\left(\begin{matrix} \abf & 0\\ 0 & 0 \end{matrix} \right)+\left(\begin{matrix} 0 & 0\\ 0 & 0 \end{matrix} \right)\left(\begin{matrix} 1 & 0\\ 0 & 1 \end{matrix} \right)=  \left(\begin{matrix} \abf & 0\\ \abf & 1 \end{matrix} \right).
\end{align*}
For the scalar zero, we find a similar behaviour. Indeed, consider now ${A=\left(\begin{matrix} \abf & 0\\ 0 & 0 \end{matrix} \right)}$ and $B=\left(\begin{matrix} 0 & 0\\ 0 & 0 \end{matrix} \right)$. Then
\begin{align*}
0\cdot AB=0\cdot\left(\begin{matrix} \abf & 0\\ 0 & 0 \end{matrix} \right)\left(\begin{matrix} 0 & 0\\ 0 & 0 \end{matrix} \right)=  \left(\begin{matrix} \abf & \abf\\ 0 & 0 \end{matrix} \right),
\end{align*}
while

\begin{align*}
0\cdot A+0\cdot B=0\cdot\left(\begin{matrix} \abf & 0\\ 0 & 0 \end{matrix} \right)+0\cdot\left(\begin{matrix} 0 & 0\\ 0 & 0 \end{matrix} \right)=  \left(\begin{matrix} \abf & 0\\ 0 & 0 \end{matrix} \right).
\end{align*}

\end{remark}

The following proposition collects some basic results on the multiplication of matrices over a common meadow by zero (both the zero matrix and the scalar zero).

\begin{proposition}
\label{P:Zero Matrix} 
Let $A$ and $B$ be square matrices of order $n$ over $M$ and $\lambda\in M$. Then 
\begin{enumerate}
\item $0\cdot AB = A\times 0_n+0_n\times B=A\times0_n\times B$;
\item $0\cdot\lambda A=\lambda\cdot 0_n+0\cdot A$;
\item $0_n\times AB=\mathcal{Z}(A)0_n+0_n \times B$;
\item $AB\times 0_n=\mathcal{Z}(B)0_n+A\times 0_n$;
\item $0_n\times A^m=A^m\times 0_n=\mathcal{Z}(A)0_n$, for $m\geq2$;
\item $0_n\times\lambda A=\lambda\cdot 0_n+0_n\times A$;
\item $\lambda A\times0_n=\lambda\cdot 0_n+A\times 0_n$.
\end{enumerate}
\end{proposition}

\begin{proof}
For Part (1), using \premeadowprop{10} from Definition~\ref{D:Premeadow}, we derive
\begin{align*}
(0\cdot AB)_{ij}&=0\cdot\sum_{t=1}^n A_{it} \cdot B_{tj} = 0 \cdot \prod_{t=1}^n A_{it} \cdot B_{tj}=0 \cdot \prod_{t=1}^n A_{it} + 0\cdot \prod_{t=1}^n B_{tj}\\
&=\sum_{t=1}^n A_{it} \cdot 0 + 0\cdot \sum_{t=1}^n B_{tj}=(A\times 0_n+0_n\times B)_{ij},
\end{align*}
which entails the first equality. The proof of the second equality is analogous.

To check Part (2), note that we have 
\[
(\lambda\cdot 0_n+0\cdot A)_{ij} = 0 \cdot \lambda+ 0\cdot \sum_{t=1}^n A_{it} = 0\cdot \lambda \sum_{t=1}^n A_{it}.
\]
Hence $0\cdot\lambda A=\lambda\cdot 0_n+0\cdot A$. 

For Part (3), using \premeadowprop{10} and Definition~\ref{D:N(A)}, we derive 
\begin{align*}
(0_n\times AB)_{ij} &= 0\cdot \sum_{k,h=1}^n A_{kh}\cdot B_{hi}
= 0 \cdot \prod_{h,k=1}^n A_{kh}+ 0\cdot \prod_{h=1}^n B_{hi} 
\\&=\mathcal{Z}(A)+0\cdot\sum_{h=1}^n B_{hi}
=(\mathcal{Z}(A)\cdot 0_n+0_n\times B)_{ij},
\end{align*} 
which proves the result.

Part (4) is similar to Part (3).

We show Part (5) by induction on \({m \geq 2}\). 
For \({m=2}\), by  Part (4) and Part (5) (with \({B=A}\)) and the fact each entries of \({0_n\times A}\) and \({A\times 0_n}\) are in the conditions of  Lemma~\ref{L:zero poly}, we conclude that 
\[
0_n \times A^2=A^2 \times 0_n = \mathcal{Z}(A)0_n.
\]
For the induction step, since matrix multiplication is associative, we have
\[
0_n\times A^{m+1}=(0_n\times A^m)\times A=\mathcal{Z}(A)0_n\times A=\mathcal{Z}(A)0_n.
\]
For $A^{m+1}\times 0_n$, the proof is similar. 

Parts (6) and (7) are similar to Part (2).
\end{proof}

\section{Determinants}\label{S:Determinants}

In this section we study properties of determinants of matrices over a common meadow. 
Some properties are the same as the corresponding properties for matrices over a field, while others hold only up to certain correction terms, given in the form of computable zero\h terms. 
As such, one may interpret these zero\h terms as a sort of error\h{terms}, and the adapted formulas as a way of sorting out the propagation of errors, much in the spirit of what happens in the case of the so\h{called} ``external numbers" \cite{DinisBerg(11),DinisBerg(book)}. 
This connection was further reinforced by the introduction of \emph{flexible meadows} in \cite{Dinis_Bottazzi}.

\begin{definition}
\label{D:determinant}
We define the \emph{determinant} of a square matrix \(A\) of order \(n\) over \(M\) by
\[
\det A = \sum_{\sigma\in \Sym(n)} \sgn(\sigma)\prod_{i=1}^n A_{i,\sigma(i)}.
\]
\end{definition}

It is immediate from the definition that the determinant is multilinear on the rows and on the columns, as in the case of matrices over a field. 
However, its behaviour under the usual elementary transformations of matrices is slightly different, as we will see below.

Note that if one of the entries of the matrix is equal to the element $\abf$, then the determinant is equal to $\abf$. The other implication does not hold in general, but only for local meadows. A \emph{local meadow} is a common meadow whose associated
directed lattice has a single penultimate vertex, i.e.\ if \( x+y=\abf\) implies that \( x=\abf\) or \(y=\abf\), or equivalently, that $x\cdot y =\abf$ implies $x=\abf$ or $y=\abf$ (see \cite[Section~4]{Dias_Dinis_Art}). For a matrix \(A\) over a local meadow we have that \(\det(A)=\abf\) if and only if one of the entries of \(A\) is equal to \( \abf\).

\begin{proposition}
\label{P:detmult}
Let $A$ be a square matrix \(A\) of order \(n\) over $M$ and let $\lambda \in M$. Then 
\[\det(\lambda A)=\lambda^n \det(A).\]
\end{proposition}
\begin{proof}
The proof is the same as for matrices over a field. Note that if $\lambda=0$, then $\det(\lambda A)=\mathcal{Z}(A)$ and if $\lambda=\abf$, then $\det(\lambda A)=\abf$ and so the result also follows in those two cases.
\end{proof}

\begin{remark}
For matrices over a field it is possible to calculate its determinant by transforming the matrix into a triangular matrix using elementary transformations. The determinant is then the product of the diagonal elements of the triangular matrix obtained, which may have a different sign depending on the number of rows (or columns) that were switched. 

For matrices over a common meadow $M$ this is no longer the case, as shown by the following example, where $a,b,c,d \in M$

\begin{align*}
A=\begin{pmatrix} a& b\\ c & d \end{pmatrix} \stackrel{L_2-ca\inv L_1}{\longrightarrow} \begin{pmatrix} a& b\\ c-ca\inv a & d-ca\inv b \end{pmatrix}.
\end{align*}

Using \commonmeadowprop{1} from Definition~\ref{D:Meadow}, we have that 
$$c-ca\inv a=c-c+0\cdot a\inv=0\cdot ca\inv.$$
Hence, by Theorem~\ref{T:det triangular},
\begin{align*}
\det \begin{pmatrix} a& b\\ 0\cdot ca\inv & d-ca\inv b \end{pmatrix} = \det(A)+0 \cdot a \inv.
\end{align*}

In this case, this method holds only if $\mathcal{Z}(A)\leq 0\cdot a\inv$, which may not always be the case. Therefore, it shows that the determinant may not be invariant for some elementary transformations. We deal with elementary transformation in Section~\ref{S:Elementary}.
\end{remark}

\begin{exmp}\label{Ex:Det}
Consider the ring \(\mathbb{Z}_6\) and let $M$ be the following ring with $\abf$.
\[\begin{tikzcd}
	{\mathbb{Z}_6} \\
	\{\abf\}
	\arrow[from=1-1, to=2-1]
\end{tikzcd}\]
Let $A=\Bigl(
\begin{smallmatrix}
[4]_6 & [1]_6 \\
[1]_6 & [1]_6
\end{smallmatrix}
\Bigr)$ be a matrix over $M$. By definition, the determinant of $A$ is equal to $[3]_6$. However, if we use Gaussian elimination on $A$ without changing the rows or columns, we will obtain $\mathbf{a}$ for the determinant, since $[4]_6\inv =\mathbf{a}$ in $M$.
\end{exmp}

\subsection{Elementary transformations}
\label{S:Elementary}

In this section we investigate how matrices over a common meadow are affected by elementary transformations. 
As we will see, row addition and column addition do not work quite as in the case of matrices over a field. 
We start by stating the two properties that are similar, and  are a direct consequence of Definition~\ref{D:determinant}.

\begin{proposition}
\label{P:elementarytranf}
Let \(A\) be a square matrix \(A\) of order \(n\) over \(M\).
\begin{enumerate}
\item If \(B\) is the matrix obtained from \(A\) by switching two rows or two columns then \({\det B = - \det A}\).
\item If \(B\) is the matrix obtained from \(A\) by multiplying one row or one column by an element \({\lambda \in M}\) then \({\det B = \lambda \det A}\).
\end{enumerate}
\end{proposition}
Note that, as a consequence of (2) in the previous proposition, if $A$ has a row composed only of zero\h{terms} then  $\det A= \mathcal{Z}(A)$.

\begin{remark}
\label{R:elem_matrix_rowmult_rowswitch}
Unlike the case of matrices over a field, elementary transformations of matrices over $M$ do not correspond to multiplication by elementary matrices. 
However, the resulting determinant is the same, whether we make an elementary transformation or we multiply by the corresponding elementary matrix. 
In its computation, an error, given by \(\mathcal{Z}(A)\), is introduced and then absorbed. 
Let us see this in the \({2 \times 2}\) case. 
By Proposition~\ref{P:calc} (3) we have
\begin{align*}
\det\left(\begin{pmatrix} a_{11} & a_{12}\\ a_{21} & a_{22} \end{pmatrix} \cdot  \begin{pmatrix} 0 & 1\\ 1 & 0 \end{pmatrix} \right) &=\det \begin{pmatrix} 0\cdot a_{11}+a_{12} & a_{11}+ 0 \cdot a_{12}\\ 0\cdot a_{21} +a_{22}& a_{21}+0\cdot a_{22} \end{pmatrix}\\
&=a_{12}\cdot a_{21}-a_{11}\cdot a_{22} + \mathcal{Z}(A)\\
&=-\det(A)+ \mathcal{Z}(A)=-\det(A). \\
\intertext{and}
\det\left(\begin{pmatrix} a_{11} & a_{12}\\ a_{21} & a_{22} \end{pmatrix} \cdot  \begin{pmatrix} \lambda & 0\\ 0 & 1 \end{pmatrix} \right) &=\det \begin{pmatrix} \lambda \cdot a_{11}+ 0 \cdot a_{12} & 0 \cdot a_{11}+ a_{12}\\ \lambda \cdot a_{21} +0 \cdot a_{22}& 0 \cdot a_{21}+a_{22} \end{pmatrix}\\
&=\lambda a_{11}\cdot a_{22}-\lambda \cdot a_{12}\cdot a_{21} + \mathcal{Z}(A)\\
&=\lambda \cdot \det(A)+ \mathcal{Z}(A)=\lambda \cdot \det(A).
\end{align*}
The case \({n \times n}\) is a simple generalisation of this one.
\end{remark}

As shown in Proposition~\ref{P:detmult} some properties of the determinant of matrices over a field are still valid for the determinant of matrices over a common meadow. 
Another example is the fact that the determinant remains unchanged when we transpose a matrix. 
However, and as we will see below, some other properties require modification to their proofs or need to be adapted to account for ``errors" in the form of zero\h{terms}. We start by showing that whenever two columns or two rows of a matrix $A$ are identical, its determinant is  equal to $\mathcal{Z}(A)$.

\begin{proposition}
\label{P:Detequallines}
Let $A$ be a square matrix \(A\) of order \(n\) over $M$. If there exist 
integers \(s,t\), with
\({1\leq s<t\leq n}\), such that \({A_{si} = A_{ti}}\), or \({A_{is}=A_{it}}\), for all  
\({i \in \{1, \ldots, n \}}\),
then
\[
\det(A)=\mathcal{Z}(A).
\]
\end{proposition}
\begin{proof}
Assume $A_{si}=A_{ti}$. Let $\theta=(s\;t)$ be the transposition that switches $s$ and $t$. Then,  $\Sym(n)=\Alt(n)\bigsqcup \Alt(n)\theta$, where $\Alt(n)$ is the alternating group on $n$ letters. Recall that the elements of $\Alt(n)$ have signal equal to $1$ and the elements of $\Alt(n)\theta$ have signal equal to $-1$. Then
\begin{align*}
\det(A)&=\sum_{\sigma\in \Sym(n)} \sgn(\sigma) A_{1,\sigma(1)}\cdots A_{n,\sigma(n)} \\
&=\sum_{\sigma\in \Alt(n)} A_{1,\sigma(1)}\cdots A_{n,\sigma(n)}\\ 
& \qquad \qquad \qquad - \sum_{\sigma\in \Alt(n)}  A_{1,\sigma(\theta(1))}\cdots A_{s,\sigma(\theta(s))}\cdots A_{t,\sigma(\theta(t))} \cdots A_{n,\sigma(\theta(n))}\\
&=\sum_{\sigma\in \Alt(n)} A_{1,\sigma(1)}\cdots A_{n,\sigma(n)}- \sum_{\sigma\in \Alt(n)}  A_{1,\sigma(1)}\cdots A_{s,\sigma(t)}\cdots A_{t,\sigma(s)} \cdots A_{n,\sigma(n)}\\
&=\sum_{\sigma\in \Alt(n)} A_{1,\sigma(1)}\cdots A_{n,\sigma(n)}- \sum_{\sigma\in \Alt(n)}  A_{1,\sigma(1)}\cdots A_{t,\sigma(t)}\cdots A_{s,\sigma(s)} \cdots A_{n,\sigma(n)}\\
&=0\cdot \sum_{\sigma\in \Alt(n)} A_{1,\sigma(1)}\cdots A_{n,\sigma(n)}\\
&=\mathcal{Z}(A).
\end{align*}
If $A_{is}=A_{it}$, the proof is similar.
\end{proof}

Note that, for any square matrix $A$, since $\det(A)$ is a polynomial on all the elements of $A$, we have that 
\begin{equation}\label{E:0det}
0\cdot \det(A)=\mathcal{Z}(A). 
\end{equation}

We now look at the determinant of a square matrix \(B\), obtained from another matrix \(A\) by adding a multiple of row \(j\) to row \(i\). Observe that an additional zero\h term is introduced, coming from the scalar multiple.

\begin{proposition}
Let \(A\) be a square matrix of order \(n\) over \(M\), let \({i,j \in \{1, \ldots , n\}}\), with \({i \ne j}\), and let \({\lambda \in M}\) . Let \(B\) be the matrix defined by
\[
B_{k,l} = 
\begin{cases}
A_{k,l}, & \text{if } k \ne i; \\
A_{k,l} + \lambda A_{j,l}, & \text{if } k = i.
\end{cases}
\]
Then \({\det B = \det A + 0 \cdot \lambda }\).
\end{proposition}
\begin{proof}
By multilinearity of the determinant, we see that \({\det B = \det A + \lambda \det A'}\), where \(A'\) is a matrix whose rows \(i\) and \(j\) are equal, so we get, by Proposition~\ref{P:Detequallines}, 
\[
\det B = \det A + \lambda  \mathcal{Z}(A') = \det A + \mathcal{Z}(A') + 0 \cdot \lambda = \det A + 0 \cdot \lambda.
\]
The last equality comes from the fact that all entries of \(A'\) occur in \(A\).
\end{proof}

\begin{remark}
\label{R:elem_matrix_rowaddition}
As it happened with row switching and multiplication of a row by an element of the meadow, adding a multiple of a row to another row is not the same as multiplying by the corresponding elementary matrix. But again in this case, the resulting determinant remains unchanged. We look again at the \({2 \times 2}\) case. We have
\begin{align*}
\det\left(\begin{pmatrix} 1 & \lambda \\ 0 & 1 \end{pmatrix} \cdot \begin{pmatrix} a_{11} & a_{12}\\ a_{21} & a_{22} \end{pmatrix} \right) &=\det \begin{pmatrix}  a_{11}+ \lambda \cdot a_{21} &  a_{12}+ \lambda \cdot a_{22}\\ 0 \cdot a_{11} + a_{21} & 0 \cdot a_{12}+ a_{22} \end{pmatrix}\\
&=a_{11}\cdot a_{22} - a_{12}\cdot a_{21} + \lambda \cdot \mathcal{Z}(A)\\
&=\det(A)+ \lambda  \cdot \mathcal{Z}(A)\\
&=\det(A)+ 0\cdot \lambda  + \mathcal{Z}(A)\\
&=\det(A)+ 0\cdot \lambda .
\end{align*}
The case \({n \times n}\) is a straightforward generalisation of this one.
\end{remark}

\subsection{Further properties of the determinant}
\begin{proposition}
\label{P:det_product}
Let $A$ and $B$ be a square matrices of order \(n\) over $M$. Then
$$
\det(A B)=\det(A) \det(B).
$$
\end{proposition}
\begin{proof}
From the definition of the determinant it follows that 
\begin{align*}
\det(AB)&=\sum_{\sigma\in \Sym(n)} \sgn(\sigma)\sum_{t_1=1}^n\cdots\sum_{t_n=1}^n A_{1,t_1}B_{t_1,\sigma(t_1)}\cdots A_{1,t_n}B_{t_n,\sigma(t_n)}\\
&=\sum_{t_1=1}^n\cdots\sum_{t_n=1}^n A_{1,t_1}\cdots A_{1,t_n} \cdot \sum_{\sigma\in \Sym(n)} \sgn(\sigma)B_{t_1,\sigma(t_1)}\cdots B_{t_n,\sigma(t_n)}.
\end{align*}
Note that  $\sum_{\sigma\in \Sym(n)} \sgn(\sigma)B_{t_1,\sigma(t_1)}\cdots B_{t_n,\sigma(t_n)}$ is the determinant of the matrix $B'=(B_{t_i,j})_{ij}$, and this determinant is equal to $ \mathcal{Z}(B')$ if there are at least two equal columns, by Proposition~\ref{P:Detequallines}. Using Equation~\ref{E:0det} and Proposition~\ref{P:calc} (3), we then derive
\begin{align*}
\det(A B)&=\sum_{\pi\in \Sym(n)} A_{1,\pi(1)}\cdots A_{1,\pi(n)} \cdot \sum_{\sigma\in \Sym(n)} \sgn(\sigma)B_{\pi(1),\sigma(1)}\cdots B_{\pi(n),\sigma(n)} +\mathcal{Z}(B)\\
&=\sum_{\pi\in \Sym(n)}\sgn(\pi) A_{1,\pi(1)}\cdots A_{1,\pi(n)}\cdot\\
& \qquad \qquad \qquad \cdot \sum_{\sigma\in \Sym(n)} \sgn(\sigma\circ\pi\inv)B_{1,\sigma\circ\pi\inv(1)}\cdots B_{n,\sigma\circ\pi\inv(n)} + \mathcal{Z}(B)\\
&=\det(A)  \det(B)+\mathcal{Z}(B)=\det(A) \det(B).\qedhere
\end{align*}
\end{proof}

In general, the determinant of a matrix is not linear with respect to addition. 
However, for matrices over a common meadow, and as shown below, that is the case when adding matrices of the form $0\cdot B$. Note that, using Proposition~\ref{P:detmult} and its proof,  we have that $\det\bigl(\lambda \cdot (0\cdot A)
\bigr)= \lambda^n \mathcal{Z}(A)=\lambda \mathcal{Z}(A)=\lambda \det(0\cdot A)$. 

\begin{proposition}
\label{P: det linear +}
Let $A,B\in\mathcal{M}_n(M)$. Then, $$\det(A+0\cdot B)=\det(A)+\mathcal{Z}(B)=\det(A)+\det(0\cdot B).$$
\end{proposition}
\begin{proof}
We have that
\begin{equation*}
\begin{split}
\det(A+0\cdot B)&=\sum_{\sigma\in \Sym(n)} \sgn(\sigma)\prod_{i=1}^n (A_{i,\sigma(i)}+0\cdot B_{i,\sigma(i)})\\
&=\sum_{\sigma\in \Sym(n)} \sgn(\sigma)\left(\prod_{i=1}^n A_{i,\sigma(i)}+0\cdot\prod_{i=1}^nA_{i,\sigma(i)} B_{i,\sigma(i)}\right)
\end{split}
\end{equation*}
Using the properties of zero\h terms, we can eliminate the zero\h term $0\cdot A_{i,\sigma(i)}$ and obtain the following:
\begin{equation*}
\begin{split}
\det(A+0\cdot B)&=\sum_{\sigma\in \Sym(n)} \sgn(\sigma)\prod_{i=1}^n A_{i,\sigma(i)}+\sum_{\sigma\in \Sym(n)}0\cdot\prod_{i=1}^nB_{i,\sigma(i)} \\
&=\det(A)+0\cdot\det(B)\\
&=\det(A)+\mathcal{Z}(B).
\end{split}
\end{equation*}
\end{proof}

\begin{definition}
\label{D:Generalized}
A \emph{generalized identity matrix of order $n$} is a square matrix  whose   diagonal terms are of the form $1+0\cdot x$ for some $x\in M$ and all other entries are zerh\h{terms}. The set of such matrices is denoted by $\mathcal{I}_n$.

A \emph{generalized zero\h{matrix}} is a matrix where every entry is a zero\h{term}. The set of such matrices is denoted by $\mathcal{O}_{m\times n}$. When \({m=n}\), we denote $\mathcal{O}_{m\times n}$ simply by $\mathcal{O}_{n}$
\end{definition}

For matrices over meadows, the determinant of a triangular matrix is not equal to the product of the elements of the diagonal, since once again some zero\h{terms} appear. For instance, if $n=2$, we have 
\begin{align*}
\det\left(\begin{matrix} a_{11} & a_{12}\\ 0 & a_{22} \end{matrix} \right)&=a_{11}a_{22}-0 \cdot a_{12}\\
&=a_{11}a_{22}+0\cdot(a_{11}a_{22})+0 \cdot a_{12}\\
&=a_{11}a_{22}+0\cdot(a_{11}a_{22}a_{12})\\
&=a_{11}a_{22}+0\cdot \mathcal{Z}(A).
\end{align*}

Note that  if the elements of the main diagonal are in  $M_{\mathcal{Z}(A)}$, then the determinant is equal to the product of the elements of the diagonal, as per usual.
The general case is proved in the following theorem.

\begin{theorem}\label{T:det triangular}
Let $A$ be a generalized square upper or lower triangular matrix over $M$ of order $n$. Then
$$
\det(A)=\prod_{i=1}^n A_{ii}+\mathcal{Z}(A).
$$
Moreover, if \(A\) is diagonal, we recover the usual equality
$\det(A)=\prod_{i}A_{ii}$.
\end{theorem}
\begin{proof}
First, we will show that the equality holds for if $A$ is upper triangular matrix over $M$. The general case will then follow from this particular case.

If \({n = 1}\), we have
\[
\det(A) = A_{11} = A_{11} + 0 \cdot A_{11} = A_{11} +\mathcal{Z}(A).
\]

If \({n = 2}\), we note that
\[
\det(A) = A_{11}A_{22} - 0 \cdot A_{12} = A_{11}A_{22} + 0 \cdot A_{11}A_{22} - 0 \cdot A_{12} = A_{11}A_{22} +\mathcal{Z}(A).
\]

Now suppose \({n \ge 3}\) and set
\(\Sym(n)^{\ast}:=\Sym(n)\backslash \{\mathbbm{1}\}\). Then, we can express the determinant of $A$ as follows:
\begin{align*}
\det(A)&=\sum_{\sigma\in \Sym(n)} \sgn(\sigma) \prod_{i=1}^n A_{i,\sigma(i)}\\
&=\prod_{i=1}^n A_{ii}+\sum_{\sigma\in \Sym(n)^{\ast}} \sgn(\sigma) \prod_{i=1}^n A_{i,\sigma(i)}.
\end{align*}
Since every element of $\Sym(n)$ is a bijection from $\{1,\dots, n\}$ onto itself, for any $\sigma\in \Sym(n)^{\ast}$ there exists at least one $i>\sigma(i)$. Thus,
$$\sum_{\sigma\in \Sym(n)^{\ast}} \sgn(\sigma) \prod_{i=1}^n A_{i,\sigma(i)}=0\cdot\prod_{\sigma\in \Sym(n)^{\ast}} \prod_{i=1}^n A_{i,\sigma(i)},$$
where we used the fact that $A_{ij}=0$, $\forall i>j$ and \premeadowprop{10} of Definition~\ref{D:Premeadow}.

Thus, by Definition~\ref{D:N(A)}, we have
\begin{align*}
\det(A)&=\prod_{i=1}^n A_{ii}+0\cdot\prod_{\sigma\in \Sym(n)^{\ast}} \prod_{i=1}^n A_{i,\sigma(i)}\\
&=\prod_{i=1}^n A_{ii}+\mathcal{Z}(A).
\end{align*}
To check this last equality, it is enough to note that, since \({n \ge 3}\), every diagonal entry occurs in some product \({\prod_{\sigma\in \Sym(n)^{\ast}} \prod_{i=1}^n A_{i,\sigma(i)}}\), since for every \({i \in \{1,\ldots, n\}}\) there is at least one permutation in \(\Sym(n)^{\ast}\) that fixes \(i\).

Now, let $A$ be a generalized upper triangular matrix over $M$. We can write $A$ as the sum \({B+0\cdot C}\), where \(C\) is a matrix containing all of entries in \(A\) that are zero\h{terms} and $B$ is an upper triangular matrix containing all the other entries of \(A\). Then, by Proposition \ref{P: det linear +}, we have that 
$$\det(A)=\det(B+0\cdot C)=\det(B)+0\cdot \det(C)=\prod_{i=1}^n A_{ii}+\mathcal{Z}(A).$$

The case where $A$ is an generalized lower triangular matrix is analogous.
Moreover, if $A$ is diagonal, then $\det(A)=\prod_{i=1}^n A_{ii}$.
\end{proof}

Since the identity and the zero matrix (generalized or not) can be considered as a generalized diagonal matrix, by Theorem~\ref{T:det triangular} we have the following result. 
\begin{corollary}
\label{C:determid}
Let \(n\) be a positive integer and let \({A \in \mathcal{I}_n}\) and \({B \in \mathcal{O}_n}\) be a generalized identity matrix and a generalized zero matrix, respectively; let \(I_n\) and \(0_n\) be the identity and zero matrices of order \(n\), respectively. Then
\begin{enumerate}
\item \({\det(I_n)=1}\);
\item \({\det(A)=1+\mathcal{Z}(A)}\);
\item $\det(0_n)=0$;
\item \({\det(B)=\mathcal{Z}(B)}\).
\end{enumerate}
\end{corollary}

\subsection{Laplace expansion}

In this section we show that the usual Laplace formula to calculate the determinant of a matrix, holds for matrices over a common meadow.

\begin{theorem}[Laplace expansion]\label{T:Laplace}
Let $A$ be a square matrix of order \(n\) over $M$. Then, for a fixed $i\in\{1,\dots,n\}$,
\[
\det(A)=\sum _{j=1}^{n}A_{ij}(-1)^{i+j}\det\bigl(A'(i,j)\bigr),
\]

where \(A'(i,j)\) is the matrix obtained from \(A\) by deleting row \(i\) and column \(j\).

Moreover, for a fixed $j\in\{1,\dots,n\}$, we have that 
\[
\det(A)=\sum_{i=1}^{n}A_{ij}(-1)^{i+j}\det\bigl(A'(i,j)\bigr),
\]
\end{theorem}
\begin{proof}
We will start with the first row. 
For each \({l \in \{1, \dots,n \}}\), let $\Sym(n)_l$ be the part of $\Sym(n)$ whose permutations \(\sigma\) satisfy \({\sigma(1)=l}\). 
We can write $\Sym(n)$ as a disjoint union of all $\Sym(n)_l$ and therefore, separate the determinant formula as shown below:
\begin{align*}
\det(A)&=\sum_{\sigma\in \Sym(n)} \sgn(\sigma) \prod^n_{k=1} A_{k,\sigma(k)}\\
&=\sum_{l=1}^n \ \sum_{\sigma\in \Sym(n)_l} \sgn(\sigma) \prod^n_{k=1} A_{k,\sigma(k)}\\
&=\sum_{l=1}^n A_{1l}\sum_{\sigma\in \Sym(n)_l} \sgn(\sigma) \prod^n_{k=2} A_{k,\sigma(k)}.
\end{align*}
Now, we will consider the matrix 
\[
A^{(1,l)}:=
\begin{pmatrix}
0 & \cdots & 0 & 1 & 0 & \cdots & 0\\ 
A_{2,1} & \cdots & A_{2,l-1} & 0 & A_{2,l+1} & \cdots & A_{2,n} \\
\vdots & & \vdots & \vdots & \vdots &  & \vdots \\
A_{n,1} & \cdots & A_{n,l-1} & 0 & A_{n,l+1} & \cdots & A_{n,n}\\ \end{pmatrix}.
\]
By calculating its determinant in the same way as above, we have that

\begin{align*}
\det(A^{(1,l)})&=\sum_{p=1}^nA^{(1,l)}_{1,p}\sum_{\sigma\in \Sym(n)_{p}}\sgn(\sigma)\prod^n_{k=2}A^{(1,l)}_{k,\sigma(k)}\\
&=\sum_{\sigma\in \Sym(n)_l}\sgn(\sigma)\prod^n_{k=2}A^{(1,l)}_{k,\sigma(k)}+0\cdot \sum_{\substack{1 \le p \le n \\ p \ne l}}\ \sum_{\sigma\in \Sym(n)_{p}}\sgn(\sigma)\prod^n_{k=2}A^{(1,l)}_{k,\sigma(k)}.
\end{align*}

In the first sum, taking \({\sigma=(1 \ l)(c \ d)}\) and \({\sigma'=(1 \ l \ c)}\), where \({c,d \in \{2,\dots,n\}}\) and \({c,d\ne l}\), we see that every entry of $A^{(1,l)}$ that is not in the row $1$ or column $l$ will occur at least once. Since the entries of $A^{(1,l)}$ in the row $1$ and column $l$ are only $0$ or $1$, we have that 
$$0\cdot \sum_{\sigma\in \Sym(n)_l}\sgn(\sigma)\prod^n_{k=2}A^{(1,l)}_{k,\sigma(k)}=\mathcal{Z}(A^{(1,l)}).$$

\noindent By Lemma~\ref{L:zero poly}, we have
\[
\det(A^{(1,l)})=\sum_{\sigma\in \Sym(n)_l}\sgn(\sigma)\prod^n_{k=2}A^{(1,l)}_{k,\sigma(k)}.
\]
Since the element $A^{(1,l)}_{k,l}$ is either $1$ or $0$ for \({k \in \{1,\dots,n\}}\), we can simplify the determinant of $A^{(1,l)}$ as the following 
\[
\det(A^{(1,l)})=\sum_{\sigma\in \Sym(n)_l}\sgn(\sigma)\prod^n_{k=2}A_{k,\sigma(k)}.
\]
Now, if \(B\) is the matrix obtained from \(A^{(1,l)}\) by by doing \({l-1}\) transpositions on column $l$ to column \(1\), we know that \({\det(A^{(1,l)})=(-1)^{l-1}\det(B)}\), by 
Proposition~\ref{P:elementarytranf}. 
Then, by doing as above with \({l=1}\), we have 
\[
\det(B)=\sum_{\sigma\in \Sym(n)_l}\sgn(\sigma)\prod^n_{k=2}B_{k,\sigma(k)}.
\]
All permutations $\sigma\in \Sym(n)_l$ are defined by restricting one permutation $\tilde{\sigma}$ of $\{2,\dots,n\}$; this allows us to consider $\tilde{\sigma}\in \Sym(n-1)$. 
Therefore, the determinant of $B$ is the same as $A'{(1,l)}$. 
So, we get
\begin{align*}
\det(A^{(1,l)})=(-1)^{l-1}\det(B)=(-1)^{l-1}\det\bigl(A'(1,l)\bigr)
\end{align*}
and we obtain the following formula for the first row:
\[
\det(A)=\sum _{j=1}^{n}A_{1,j}(-1)^{1+j}\det \bigl(A'(1,j)\bigr).
\]
For the other row, we have to use $k-1$ transpositions of the row to switch the $k$th row and the first and using the same process as above. 

For a fixed collumn \(j\), with \({j \in \{1,\dots,n\}}\), the proof is the same as for a fixed row \(i\), since \({\det(A)=\det(A^T)}\).  
\end{proof}

\section{Inverses}\label{S:Inverses}

Axiom \commonmeadowprop{1} postulates that if $M$ is a common meadow, and $x\in M$, then the inverse of $x$, denoted by $x\inv$, satisfies $x\cdot x\inv=1+0\cdot x\inv$. As it turns out, a similar equation is satisfied by matrices over $M$.

One way to calculate the inverse of an invertible matrix over a field is by using the adjoint matrix. To get a sort of inverse matrix for matrices over a common meadow, we start by extending the idea of the adjoint matrix to this setting.

\begin{definition}
\label{D:adjoint}
Let $A$ be a square matrix of order \(n\) with coefficients over a common meadow. Then the \emph{adjoint matrix} of $A$, denoted by $\adj(A)$ is defined by 
$$
(\adj A)_{ij}= (-1)^{i+j}\det \bigl( A'(j,i) \bigr),
$$
where $A'(j,i)$ is the matrix obtained from $A$ by deleting row $j$ and column $i$.
\end{definition}

\begin{exmp}\label{Ex:2x2}
Let \(A\) and \(B\) be \(2 \times 2\) matrices over a common meadow \(M\). If we write
\begin{align*}
A &= 
\begin{pmatrix}
a_{11} & a_{12} \\
a_{21} & a_{22}
\end{pmatrix}
&&\text{and}&
B &= 
\begin{pmatrix}
b_{11} & b_{12} \\
b_{21} & b_{22}
\end{pmatrix},
\end{align*}
we have
\begin{align*}
\adj A &= 
\begin{pmatrix}
a_{22} & -a_{12} \\
-a_{21} & a_{11}
\end{pmatrix}, 
&&\text{and}&
\adj B &= 
\begin{pmatrix}
b_{22} & -b_{12} \\
-b_{21} & b_{11}
\end{pmatrix}.
\end{align*}
We can easily check that, as in the case of matrices over a field, we have
\[
\adj (AB) = 
\begin{pmatrix}
a_{21}b_{12}+a_{22}b_{22} & 
-(a_{11}b_{12}+a_{12}b_{22}) \\
-(a_{21}b_{11}+a_{22}b_{21}) & 
a_{11}b_{11}+a_{12}b_{21}
\end{pmatrix}
= (\adj B)(\adj A).
\]
\end{exmp}

We will see in Theorem~\ref{P:adjoint_of_the_product} that the equality we have just checked in the previous example holds in general for square matrices over common meadows. 
However, the proof is subtle, as the computation of \(\adj (AB)\) yields zero\h{terms}, which are later absorbed by other summands.  
We illustrate this in the following example, for \({3 \times 3}\) matrices.

\begin{exmp}
Let \(A\) and \(B\) be \(3 \times 3\) matrices over a common meadow \(M\). Let us compute the entry \((1,2)\) of \(\adj (AB)\):
\begin{align*}
\bigl( \adj (AB) \bigr)_{12} &= 
(-1)^{1+2}\det \bigl( (AB)'(2,1) \bigr) \\
&= - \det
\begin{pmatrix}
(AB)_{12} & (AB)_{13} \\
(AB)_{32} & (AB)_{33} 
\end{pmatrix}
\displaybreak[0]
\\
&= -
( A_{11}B_{12} + A_{12}B_{22} + A_{13}B_{32} )
( A_{31}B_{13} + A_{32}B_{23} + A_{33}B_{33} )
\\
& \qquad +
( A_{11}B_{13} + A_{12}B_{23} + A_{13}B_{33} )
( A_{31}B_{12} + A_{32}B_{22} + A_{33}B_{32} )
\displaybreak[0]
\\
&= -
( A_{11}A_{31}B_{12}B_{13} + A_{11}A_{32}B_{12}B_{23} + A_{11}A_{33}B_{12}B_{33} \\
& \qquad\qquad + 
A_{12}A_{31}B_{13}B_{22} + A_{12}A_{32}B_{22}B_{23} + A_{12}A_{33}B_{22}B_{33} \\
& \qquad\qquad + 
A_{13}A_{31}B_{13}B_{32} + A_{13}A_{32}B_{23}B_{32} + A_{13}A_{33}B_{32}B_{33} )
\\
& \qquad +
( A_{11}A_{31}B_{12}B_{13} + A_{11}A_{32}B_{13}B_{22} + A_{11}A_{33}B_{13}B_{32} \\
& \qquad\qquad + A_{12}A_{31}B_{12}B_{23} + A_{12}A_{32}B_{22}B_{23} + A_{12}A_{33}B_{23}B_{32} \\
& \qquad\qquad + A_{13}A_{31}B_{12}B_{33} + A_{13}A_{32}B_{22}B_{33} + A_{13}A_{33}B_{32}B_{33} )
\displaybreak[0]
\\
&= 
0 \cdot A_{11}A_{12}A_{13}A_{31}A_{32}A_{33}B_{12}B_{13}B_{22}B_{23}B_{32}B_{33} \\
& \qquad -
( A_{11}A_{32}B_{12}B_{23} + A_{11}A_{33}B_{12}B_{33} + A_{12}A_{31}B_{13}B_{22} \\
& \qquad\qquad + A_{12}A_{33}B_{22}B_{33} + 
A_{13}A_{31}B_{13}B_{32} + A_{13}A_{32}B_{23}B_{32} )
\\
& \qquad +
( A_{11}A_{32}B_{13}B_{22} + A_{11}A_{33}B_{13}B_{32} + A_{12}A_{31}B_{12}B_{23} \\
& \qquad\qquad + A_{12}A_{33}B_{23}B_{32} + A_{13}A_{31}B_{12}B_{33} + A_{13}A_{32}B_{22}B_{33} ).
\end{align*}
On the other hand, if we compute the entry \((1,2)\) of the product \((\adj B)(\adj A)\), we get:
\begin{align*}
\bigl( (\adj B)(\adj A) \bigr)_{12} &= 
-( A_{11}A_{32}B_{12}B_{23} + A_{11}A_{33}B_{12}B_{33} + A_{12}A_{31}B_{13}B_{22} \\
& \qquad\qquad + A_{12}A_{33}B_{22}B_{33} + 
A_{13}A_{31}B_{13}B_{32} + A_{13}A_{32}B_{23}B_{32} )
\\
& \qquad +
( A_{11}A_{32}B_{13}B_{22} + A_{11}A_{33}B_{13}B_{32} + A_{12}A_{31}B_{12}B_{23} \\
& \qquad\qquad + A_{12}A_{33}B_{23}B_{32} + A_{13}A_{31}B_{12}B_{33} + A_{13}A_{32}B_{22}B_{33} ).
\end{align*}

The difference between the two expressions is the zero\h{term} 
\begin{equation}
\label{eq:exampleadjointproductzeroterm}
0 \cdot A_{11}A_{12}A_{13}A_{31}A_{32}A_{33}B_{12}B_{13}B_{22}B_{23}B_{32}B_{33}.
\end{equation}
Using Proposition~\ref{P:calc}, we see that this zero\h{term} is absorbed by the other terms (it is easy to check that each \(A_{ij}\) and each \(B_{ij}\) occurring in \eqref{eq:exampleadjointproductzeroterm} also occurs in at least one of the other terms -- in fact, each one occurs in four terms, but one would be enough). Therefore, we have the equality
\[
\bigl( \adj (AB) \bigr)_{12} = 
\bigl( (\adj B)(\adj A) \bigr)_{12}.
\]
\end{exmp}

\begin{theorem}
\label{P:adjoint_of_the_product}
Let $A$ and $B$ be square matrices of order \(n\) over \(M\). Then 
\[
\adj(AB)=(\adj B)(\adj A).
\]
\end{theorem}
\begin{proof}
For each \(p \in \{1, \ldots, n\}\), define the injection \({ \hat{p}: \{1,\ldots,n-1\} \to \{1,\ldots,n\} }\) by
\[
\hat{p}(k) =
\begin{cases}
k, & \text{if } k<p; \\
k+1, & \text{if } k \ge p.
\end{cases}
\]
By Definition \ref{D:adjoint}, we have 
\begin{align*}
\bigl( \adj (AB) \bigr)_{ij} &= (-1)^{i+j} \det \bigl( (AB)'(j,i) \bigr) 
\\
&=(-1)^{i+j} \sum_{\sigma\in \Sym(n-1)} \sgn(\sigma) \prod_{k=1}^{n-1} (AB)_{ \hat{j}(k), \hat{i}( \sigma(k) ) } 
\displaybreak[0]
\\
&=(-1)^{i+j} \sum_{\sigma\in \Sym(n-1)} \sgn(\sigma) \prod_{k=1}^{n-1} \sum_{s=1}^n A_{ \hat{j}(k), s } \cdot B_{ s, \hat{i} ( \sigma(k) ) } 
\displaybreak[0]
\\
&=(-1)^{i+j} \sum_{\sigma\in \Sym(n-1)} \sgn(\sigma) \sum_{1 \le s_1 , \ldots , s_{n-1} \le n} \ \prod_{k=1}^{n-1} A_{ \hat{j}(k), s_k } \cdot B_{ s_k, \hat{i} ( \sigma(k) ) } \\
&=(-1)^{i+j} \sum_{1 \le s_1 , \ldots , s_{n-1} \le n} \ \sum_{\sigma\in \Sym(n-1)} \sgn(\sigma) \prod_{k=1}^{n-1} A_{ \hat{j}(k), s_k } \cdot B_{ s_k, \hat{i} ( \sigma(k) ) }.
\end{align*}
Let us look carefully at this last expression. Given a set of integers \({s_1, \ldots,s_{n-1}}\), suppose \({s_{k_1}=s_{k_2}}\) for some pair of distinct integers \(k_1,k_2\). Take any permutation \({\sigma\in \Sym(n-1)}\), and consider the permutation \({\sigma' = \sigma \cdot (k_1 \ k_2)}\), i.e. the product of \(\sigma\) by the transposition \((k_1 \ k_2)\). 
Then, since 
\[
{B_{ s_{k_1}, \hat{i} ( \sigma(k_1) ) } = B_{ s_{k_2}, \hat{i} ( \sigma'(k_2) ) } } \quad \text{and} \quad {B_{ s_{k_2}, \hat{i} ( \sigma(k_2) ) } = B_{ s_{k_1}, \hat{i} ( \sigma'(k_1) ) } },
\]
it is straightforward to check that
\[ 
\prod_{k=1}^{n-1} A_{ \hat{j}(k), s_k } \cdot B_{ s_k, \hat{i} ( \sigma(k) ) } = \prod_{k=1}^{n-1} A_{ \hat{j}(k), s_k } \cdot B_{ s_k, \hat{i} ( \sigma'(k) ) } .
\]
Since \(\sigma\) and \(\sigma'\) have opposite signs, these two terms yield the zero\h{term}
\[ 
0 \cdot \prod_{k=1}^{n-1} A_{ \hat{j}(k), s_k } \cdot B_{ s_k, \hat{i} ( \sigma(k) ) } .
\]
Since every entry \(A_{uv}\), with \({u \ne j}\) and every entry \(B_{uv}\), with \({v \ne i}\) occurs in some term \(\prod_{k=1}^{n-1} A_{ \hat{j}(k), s_k } \cdot B_{ s_k, \hat{i} ( \sigma(k) ) }\), for a choice of integers \({s_1, \ldots,s_{n-1}}\) not all distinct, we see that the sum of these terms yields the zero\h{term}
\[ 
0 \cdot \prod_{ \substack{ 1 \le u,v \le n \\ u \ne j } } A_{uv} \cdot \prod_{ \substack{ 1 \le u,v \le n \\ v \ne i } } B_{uv} .
\]
On the other hand, if the integers \({s_1, \ldots,s_{n-1}}\) are all distinct, there exist some \({p \in \{1, \ldots, n\}}\) and \({\tau \in \Sym(n-1)}\) such that for all \({k \in \{1, \ldots, n-1\}}\) we have \({s_k= \hat{p}\bigl(\tau(k)\bigr)}\).
Hence
\begin{align*}
\bigl( \adj (AB) \bigr)_{ij} &= 0 \cdot \prod_{ \substack{ 1 \le u,v \le n \\ u \ne j } } A_{uv} \cdot \prod_{ \substack{ 1 \le u,v \le n \\ v \ne i } } B_{uv} \\
& \quad +(-1)^{i+j} \sum_{p=1}^n \ \sum_{\tau,\sigma\in \Sym(n-1)} \sgn(\sigma) \prod_{k=1}^{n-1} A_{ \hat{j}(k), \hat{p}(\tau(k)) } \cdot B_{ \hat{p}(\tau(k)), \hat{i} ( \sigma(k) ) }.
\end{align*}
Finally, we may observe that every element \(A_{uv}\) or \(B_{uv}\) in the zero\h{term} above also occurs in terms in the second row. 
Therefore, using Proposition~\ref{P:calc}, we see that the zero\h{term} above is absorbed by the sum of the other terms, and we get
\[
\bigl( \adj (AB) \bigr)_{ij} = (-1)^{i+j} \sum_{p=1}^n \ \sum_{\tau,\sigma\in \Sym(n-1)} \sgn(\sigma) \prod_{k=1}^{n-1} A_{ \hat{j}(k), \hat{p}(\tau(k)) } \cdot B_{ \hat{p}(\tau(k)), \hat{i} ( \sigma(k) ) }.
\]

On the other hand, we have
\begin{align*}
\bigl( (\adj B) (\adj A) \bigr)_{ij} &= \sum_{p=1}^n (\adj B)_{ip} (\adj A)_{pj} \\
&= \sum_{p=1}^n (-1)^{i+p} \det \bigl( B'(p,i) \bigr) (-1)^{p+j} \det \bigl( A'(j,p) \bigr) 
\displaybreak[0]
\\
&= \sum_{p=1}^n (-1)^{i+j} \sum_{\sigma \in \Sym(n-1)} \sgn(\sigma) \prod_{k=1}^{n-1} B_{ \hat{p}(k), \hat{i}( \sigma(k) ) } \\
& \qquad \qquad \cdot \sum_{\tau \in \Sym(n-1)} \sgn(\tau) \prod_{k=1}^{n-1} A_{ \hat{j}(k), \hat{p}( \tau(k) ) } 
\displaybreak[0]
\\
&= (-1)^{i+j} \sum_{p=1}^n \ \sum_{\sigma, \tau \in \Sym(n-1)} \sgn(\sigma)\sgn(\tau) \prod_{k=1}^{n-1} B_{ \hat{p}( \tau(k) ), \hat{i}( \sigma(k) ) } \\
& \qquad \qquad \cdot \sum_{\tau \in \Sym(n-1)} \sgn(\tau) \prod_{k=1}^{n-1} A_{ \hat{j}(k), \hat{p}( \tau(k) ) } \\
&= (-1)^{i+j} \sum_{p=1}^n \ \sum_{\sigma, \tau \in \Sym(n-1)} \sgn(\sigma) \prod_{k=1}^{n-1} A_{ \hat{j}(k), \hat{p}( \tau(k) ) } B_{ \hat{p}(k), \hat{i}( \sigma(k) ) },   
\end{align*}
hence we get the equality.
\end{proof}

\begin{definition}
Let $A$ be a matrix over $M$. We define auxiliary matrices $R_A$ and $C_A$ as follows
\[
(R_A)_{ij}=
\begin{cases}  
\det(A) & i=j\\ 
0\cdot\prod_{1 \le k,h \le n,\ k\ne j} A_{kh} & i \neq j
\end{cases}
\] 
and
\[
(C_A)_{ij}=
\begin{cases}  
\det(A) & i=j\\ 
0\cdot\prod_{1 \le k,h \le n, \ h\ne i} A_{kh} & i \neq j
\end{cases}
\]
\end{definition}

The following proposition provides further results relating to the adjoints of matrices over a common meadow.

\begin{proposition}
\label{P:adjoint properties}
Let $A$ and $B$ be square matrices of order $n$ over $M$, and let $k \in M$. Then
\begin{enumerate}
\item $A(\adj A)=R_A$; 
\item $(\adj A)A=C_A$; 
\item $\adj(kA)=k^{n-1}(\adj A)$;
\item $\adj(A^T)=(\adj A)^T$.
\end{enumerate}
\end{proposition}
\begin{proof}
\begin{inparaenum}
\item By Definition \ref{D:adjoint}, we have that $(\adj A)_{ij}=(-1)^{i+j}\det\bigl(A'(j,i)\bigr)$.
Then
\[
\bigl(A(\adj A)\bigr)_{ij}=\sum_{k=1}^n (-1)^{j+k}A_{ik}\det\bigl(A'(j,k)\bigr)
\]
By Laplace's Theorem  we have that $\det(A)=\sum_{k=1}^n (-1)^{k+j}A_{jk}\det\bigl(A'(j,k)\bigr)$. Also, by Proposition~\ref{P:Detequallines}, for $i\ne j$  
\[
\sum_{k=1}^n (-1)^{j+k}A_{ik}\det \bigl(A'(j,k) \bigr) = 0 \cdot \prod_{ \substack{ 1 \le k,h \le n \\ k \ne j } } A_{kh}.
\]
Hence
\begin{align*}
\bigl(A(\adj A)\bigr)_{ij} &=
\begin{cases} 
\det(A),\text{ if }i=j; \\[2mm]
0\cdot\prod_{1 \le k,h \le n, \ k \ne j } A_{kh},\text{ if }i\ne j
\end{cases}
\\
&= (R_A)_{ij}
\end{align*}
Part \item is similar to Part (1). 
Parts \item and \item can be checked in the same way as in the case of matrices over a field.
\end{inparaenum}
\end{proof}

\begin{remark}
The proof of Parts $(1)$ and $(2)$ of Proposition~\ref{P:adjoint properties} also shows that the property ${A (\adj A)=(\adj A) A=\det(A)I_n}$ does not hold for matrices over $M$ since their entries, for $i\ne j$, do not contain (in general) all entries of $A$.
\end{remark}

As for the case of the determinant (cf.\ Proposition \ref{P: det linear +}), the adjoint is linear with respect to addition with a zero\h{matrix}, as shown in the following proposition.

We also see that the properties of the generalized identity and zero matrices are as expected.

\begin{proposition}
\label{P: adjoint linear +}
Let \(n\) be a positive integer and let $A$ and $B$ be square matrices in $\mathcal{M}_n(M)$.  Let also \({C \in \mathcal{I}_n}\) and \({D\in \mathcal{O}_n}\) be a generalized identity matrix and a generalized zero matrix, respectively. Then
\begin{enumerate}
\item $\adj(A+0 \cdot B)= \adj A + 0 \cdot \adj B$;
\item $\adj I_n = I_n$;
\item $\adj C =I_n+0\cdot\adj C$;
\item $\adj D=0\cdot\adj D$;
\item $\adj 0_n =0_n$.
\end{enumerate}
\end{proposition}
\begin{proof}
\begin{inparaenum}
\item Since the entry $\adj(A+0\cdot B)_{ij}=(-1)^{i+j}\det\bigl((A+0\cdot B)'(j,i)\bigr)$, we can use Proposition~\ref{P: det linear +} to obtain 
\[
\det\bigl((A+0\cdot B)'(j,i)\bigr)=\det\bigl(A'(j,i)\bigr)+0\cdot\det\bigl(B'(j,i)\bigr).
\]
Then $\adj(A+0\cdot B)=\adj A + 0 \cdot \adj B$.
To show Part \item let $I_n$ be the identity matrix of order $n$. Then, for $0\leq i,j\leq n$, we have that the entry of the adjoint of $I_n$ is given by: 
\[
(\adj I_n)_{ij}=
\begin{cases}  
1, & i=j\\ 
0, & i \neq j
\end{cases}
\]
where we used Theorem~\ref{T:det triangular}. 
Therefore, the adjoint of the identity matrix is himself.
Part \item is an immediate consequence of Part (1) and Part (2).
Part \item is immediate from Proposition \ref{P:adjoint properties} (4).
Part \item is an immediate consequence of Part (4).
\end{inparaenum}
\end{proof}
We can apply the determinant to the equality in Proposition~\ref{P:adjoint properties} ($1$) to obtain 
\begin{equation}\label{E:det1}
\det(A)\det(\adj A) = \det(R_A).
\end{equation}
Since $R_A$ is a generalized diagonal matrix, by Theorem~\ref{T:det triangular}, its determinant is equal to 
\begin{equation}\label{E:det2}
\det(R_A)=\det(A)^n+\mathcal{N}(A)=\det(A)^n.
\end{equation}
Hence $\det(A)\det(\adj A) = \det(A)^n$. 
However, applying $\det(A)\inv$ to both sides yields $$\det(\adj A)+0\cdot \det(A)\inv = \det(A)^{n-1}+0\cdot\det(A)\inv$$
which does not prove that $\det(\adj A)=\det(A)^{n-1}$. 
Even though the usual proof does not work, the result still holds. 
A similar reasoning can be done about the property $\adj(\adj A)=\det(A)^{n-2}A.$ 
We prove these two properties in the following section (Proposition~\ref{P:detadj}) since the proof requires some extra notions introduced there.

\begin{proposition}
\label{P:zero adjoint}
Let $A$ be a square matrix over $M$ of order $n$. Then
\[
\mathcal{Z}(\adj A) = 0 \cdot \det(\adj A) = 0 \cdot \det(A)=\mathcal{Z}(A).
\]
\end{proposition}
\begin{proof}
If $n=2$, then it is straightforward to check that $\det(\adj A)=\det(A)$ (see Example~\ref{Ex:2x2}) and, therefore, $0\cdot\det(\adj A)=0\cdot\det(A)$.
    
Suppose that $n>2$. Combining Equations \eqref{E:det1} and \eqref{E:det2} we obtain that 
\[
\det(A)\det(\adj A) = \det(A)^n.
\]
By Proposition~\ref{P:calc} ($1$),
\[
0\cdot \det(A)\det(\adj A) = 0\cdot\det(A)^n=0\cdot \det(A),
\]
which implies, by Lemma~\ref{L:order}, that $0\cdot\det(A)\leq 0\cdot\det(\adj A)$.
By Definition~\ref{D:determinant}, we have
\[\det(\adj A )=\sum_{\sigma\in \Sym(n)}\sgn(\sigma)\prod_{i=1}^n (-1)^{i+\sigma(i)} \det \bigl( A'(\sigma(i),i) \bigr).
\]
If we take $\sigma=\mathbbm{1}$, then the determinant of the adjoint of $A$ contains the  element
\[
\prod_{i=1}^n  \det\bigl( A'(i,i) \bigr).
\]
Clearly, $\det\bigl(A'(1,1)\bigr)$ and $\det\bigl(A'(n,n)\bigr)$ contain all entries $A_{kh}$, with $(k,h)\ne (1,n)$ and $(k,h)\ne(n,1)$. To obtain the entries $A_{1n}$ and $A_{n1}$, it is sufficient to take $\det\bigl(A'(2,2)\bigr)$. Thus,
\[
0\cdot\prod_{i=1}^n  \det\bigl( A'(i,i) \bigr)=0\cdot\det(A).
\]
Then, by Lemma~\ref{L:zero poly}, we have
\begin{align*}
0\cdot\det(\adj(A))&=0\cdot\sum_{\sigma\in \Sym(n)}\sgn(\sigma)\prod_{i=1}^n (-1)^{i+\sigma(i)} \det \bigl( A'(\sigma(i),i) \bigr)\\
&=0\cdot\det(A)\sum_{\sigma\in \Sym(n)}\sgn(\sigma)\prod_{i=1}^n (-1)^{i+\sigma(i)} \det \bigl( A'(\sigma(i),i) \bigr)\\
&=0\cdot\det(A),
\end{align*}
as we wanted.
\end{proof}

Recall that if $A$ is an invertible square matrix over a field then it holds that $A\inv=\det(A)\inv \adj A$. 
We show that, for a matrix $A$ over a common meadow, the matrix $(\det(A)\inv \adj A)$ is indeed a sort of inverse for $A$, up to a correcting term in terms of a matrix of zero\h{terms}. 
Let us start with the $2 \times 2$ case.

\begin{exmp}
\label{Ex:2by2}
Let   
$A=
\bigl(\begin{smallmatrix}
a & b \\
c & d 
\end{smallmatrix}
\bigr)
$ 
be a  ${2 \times 2}$ matrix over $M$. 
Then, the adjoint matrix of $A$ is the matrix
\[
\adj A=
\begin{pmatrix}
d & -b \\
-c & a 
\end{pmatrix}
\]
By computing $A (\det(A)\inv \adj A)$ and using Proposition~\ref{P:AlambdaB} we get 
\begin{align*}
\begin{pmatrix}
a & b \\
c & d 
\end{pmatrix} 
\left(\det(A)\inv
\begin{pmatrix}
d & -b \\
-c & a 
\end{pmatrix}\right)&= \det(A)\inv
\begin{pmatrix}
a & b \\
c & d 
\end{pmatrix}
\begin{pmatrix}
d & -b \\
-c & a 
\end{pmatrix}
\\
&=\det(A)\inv
\begin{pmatrix}
a\cdot d- b\cdot c & a\cdot b-a\cdot b \\
c\cdot d-c\cdot d & a\cdot d- b\cdot c 
\end{pmatrix}\\[2mm]&
=\det(A)\inv
\begin{pmatrix}
\det(A) & 0\cdot a\cdot b \\
0\cdot c\cdot d & \det(A) 
\end{pmatrix}\\
&=
\begin{pmatrix}
\det(A)\inv \cdot \det(A) & 0\cdot a\cdot b\cdot \det(A)\inv \\
0\cdot c\cdot d\cdot \det(A)\inv & \det(A)\inv \cdot \det(A) 
\end{pmatrix}
\\[2mm]
&=
\begin{pmatrix}
1+0\cdot \det(A)\inv & 0\cdot \det(A)\inv \\
0\cdot \det(A)\inv & 1+0\cdot \det(A)\inv 
\end{pmatrix}
\\[2mm]
&=
\begin{pmatrix}
1 & 0\\
0& 1
\end{pmatrix}
+
\begin{pmatrix}
0\cdot \det(A)\inv & 0\cdot \det(A)\inv \\
0\cdot \det(A)\inv & 0\cdot \det(A) \inv
\end{pmatrix}
\\[2mm]
&=
\begin{pmatrix}
1 & 0\\
0& 1
\end{pmatrix} 
+ \det(A)\inv
\begin{pmatrix}
0 & 0\\
0& 0
\end{pmatrix}
\end{align*}
\end{exmp}

\begin{definition}   
Let $A$ be a square matrix of order $n$ over $M$. We define (with abuse of language and notation) the \emph{inverse} of $A$, and denote it by $A\inv$, as the matrix defined by 
\[
A\inv = \det(A)\inv \adj A.
\]
\end{definition}

\begin{remark}
Clearly, for any square matrix $A$ over $M$, we have that \(A\inv\) lies in \(\mathcal{M}(M_{0\cdot\det(A)\inv})\).
This is because $0\cdot A\inv=\det(A)\inv 0_n$, by Lemma \ref{L:zero poly}. In particular, if $A\in\mathcal{M}(M_{0\cdot A_{11}})$, that is, if all the entries of $A$ come from the same ring, then one easily sees that $A^{-1}$ is just the usual inverse if and only if $\det(A)$ is invertible in the ring $M_{0\cdot A_{11}}$. 
\end{remark}

\begin{exmp}
    Consider the meadow $M$ defined by the following directed lattice
    \[\begin{tikzcd}
	{(\mathbb{Z})_1} \\
	{(\mathbb{R})_2} \\
	{\{\abf\}}
	\arrow[from=1-1, to=2-1]
	\arrow[from=2-1, to=3-1]
\end{tikzcd}\]

Consider the following matrix  
$$
A=\begin{pmatrix}
    (2)_1 & (0)_1\\ (0)_1&(0)_1
\end{pmatrix} 
$$

Clearly, all entries of $A$ belong to the ring $(\mathbb{Z})_1$ but the same does not hold for the entries of its inverse  $(\mathbb{Z})_1$
$$
A\inv=\begin{pmatrix}
    (\frac{1}{2})_2 & (0)_2\\ (0)_2&(0)_2
\end{pmatrix} 
$$
\end{exmp}

\begin{proposition}\label{I:Inverse matrix}
Let $A$ be a square matrix of order $n$ over $M$. Then
$$A A \inv =I_n+\det(A)\inv 0_n=I_n+\mathcal{Z}(A)\inv 0_n=A\inv  A.$$
\end{proposition}\vspace{0.1cm}
\begin{proof}
By Definition \ref{D:adjoint}, we have that $(\adj(A))_{ij}=(-1)^{i+j}\det(A'(j,i))$.
Then, using Proposition \ref{P:adjoint properties} $(1)$, we have the following:
\begin{align*}
(AA\inv)_{ij}&=\det(A)\inv(A\times \adj A)_{ij}\\
&=\det(A)\inv\cdot (R_A)_{ij}
\end{align*}
Since $0\cdot\prod_{1 \le k,h \le n,\ k\ne j} a_{kh} \geq \mathcal{Z}(A)\geq0\cdot\det(A)\inv$, by Lemma~\ref{L:zero poly}. and also ${m\inv\cdot m=1+0\cdot m\inv}$ for all ${m\in M}$, we can write the entry $(AA\inv)_{ij}$ as
$$(AA\inv)_{ij}=
\begin{cases} 
1+0\cdot\det(A)\inv, &\text{if }i=j; \\[2mm]
0\cdot\det(A)\inv, &\text{if }i\ne j.
\end{cases}$$

Hence $A A^{-1}=I_n+\det(A)^{-1}\cdot 0_n$.  For $A^{-1} A$, the proof is analogous, swapping the indices \(i\) and \(j\).
\end{proof}

\begin{remark}
Note that $0\cdot\prod_{i,j=1}^n \det\bigl(A'(j,i)\bigr)=\mathcal{Z}(A)$. For $n>2$, this can be shown by taking $\det\bigl(A'(1,1)\bigr)$, $\det\bigl(A'(n,n)\bigr)$ and $\det\bigl(A'(2,2)\bigr)$, which will contain all the entries of $A$. For $n=2$, we simply take all possible $\det\bigl(A'(j,i)\bigr)$.
\end{remark}

We show that for inverses of matrices over $M$ many of the properties of the inverses of matrices over a field are either preserved or can be adapted. We start by establishing a property for the determinant of the inverse matrix.

\begin{lemma}
\label{L:zero_inv_matrix}
Let $A$ be a square matrix over $M$. Then
\begin{align*}
0\cdot\det(A)\inv=0\cdot\det(A\inv)=\mathcal{Z}(A\inv).
\end{align*}
\end{lemma}
\begin{proof}
By Definition~\ref{D:adjoint}, each entry of $A\inv$ is in the form 
\[
(-1)^{i+j}\det\bigl(A'(j,i)\bigr)\cdot\det(A)\inv.
\]
Using  \premeadowprop{10} from Definition \ref{D:Premeadow} and, the fact that $0\cdot m^k=0\cdot m$ for $k>0$ natural and $m\in M$, we can conclude that
\[
\mathcal{Z}(A\inv)=0\cdot\det(A)\inv\prod_{i,j=1}^n \det\bigl(A'(j,i)\bigr).
\]
Since each $\det\bigl(A'(j,i)\bigr)$ is in the same form as in Lemma~\ref{L:zero poly}, we obtain that $0\cdot\det\bigl(A'(j,i)\bigr)$ is less or equal to $\mathcal{Z}(A)$. 
Hence,
\[
\mathcal{Z}(A\inv)=0\cdot\det(A)\inv.
\]
This concludes the proof since, by definition, $\mathcal{Z}(A\inv)=0\cdot\det(A\inv)$.
\end{proof}

Using the properties of determinants and the Lemma \ref{L:zero_inv_matrix}, we can now show that the determinant of $A\inv$ is equal to the inverse of the determinant of $A$ for any square matrix $A$ over $M$.

\begin{theorem} Let $A$ be a matrix over $M$. Then $\det(A\inv)=\det(A)\inv.$
\end{theorem}

\begin{proof}
We have that 
\begin{align*}
\det(A)\det(A\inv)&=\det(A A\inv)\\
&=\det(I_n+\det(A)\inv 0_n)\\
&=(1+0\cdot \det(A)\inv)^n+ \mathcal{Z}(I_n+\det(A)\inv 0_n)\\
&=1+0\cdot\det(A)\inv+ 0 \cdot \det(A)\inv\\
&=1+0\cdot\det(A)\inv
\end{align*}
Multiplying both sides by $\det(A)\inv$, by \commonmeadowprop{1} and Proposition~\ref{P:calc} (1) we obtain
\begin{align*}
 \det(A)\inv \det(A)\det(A\inv)=\det(A)\inv + 0\cdot \det(A)\inv,
\end{align*}
   which is equivalent to
\begin{align*}
 (1+0\cdot \det(A)\inv) \det(A\inv)=\det(A)\inv.
\end{align*}
   Then, using Lemma~\ref{L:zero_inv_matrix} and Proposition~\ref{P:calc} (1) we derive
\begin{align*}
 \det(A)\inv&=(1+0\cdot \det(A)\inv) \det(A\inv)\\
 &=\det(A\inv)+0 \cdot \det(A)\inv\det(A\inv)\\
 &=\det(A\inv)+0 \cdot \det(A)\inv\\
 &= \det(A \inv)+0 \cdot \det(A\inv)\\
 &= \det(A\inv).
\end{align*}
\end{proof}

The following proposition gives some results related to the inverse of matrices over a common meadow. Part (4) and Part (5) are analogues of the common meadows axioms~\commonmeadowprop{3} and \commonmeadowprop{1}, respectively, while Part (2) can be seen as an analogue of \commonmeadowprop{2}.
    
\begin{proposition}\label{P: matrix inv}
Let $A$ and $B$ be square matrices of order $n$ over $M$, and $k \in M$. Then
\begin{enumerate}
\item $(kA)\inv=k\inv A\inv$;
\item $(AB)\inv=B\inv A\inv$;
\item $(A^T)\inv=(A\inv)^T$;
\item $(AA\inv)\inv=(I_n+\det(A)\inv\cdot 0_n)\inv=I_n+\det(A)\inv\cdot 0_n=AA\inv$;
\item $(A\inv)\inv = A+\det(A)\inv 0_n$;
\item $(A+k\cdot 0_n)\inv=A\inv$, if $k\ge\mathcal{Z}(A)$ or $k=\det(A)\inv$.
\end{enumerate}
\end{proposition}
\begin{proof}
\begin{asparaenum}
\item By Definition~\ref{D:adjoint}, the inverse of the matrix $kA$ is given by:
$$(kA)\inv = \det(kA)\inv \adj(kA).$$
By Proposition~\ref{P:adjoint properties} $(3)$ and the properties of the determinant, we can then write the inverse as
\begin{equation*}
\begin{split}
(kA)\inv =&(k^n)\inv\det(A)\inv k^{n-1} \adj A \\
=&k\inv (1+0\cdot k\inv) A\inv\\
=&k\inv A\inv.
\end{split}
\end{equation*}

\item Consequence of Theorem \ref{P:adjoint_of_the_product} and Proposition \ref{P:det_product}.

\item Consequence of Proposition \ref{P:adjoint properties} $(6)$.

\item From Proposition \ref{P: adjoint linear +}, we know that
$$ \adj(I_n+\det(A)\inv 0_n)=I_n+\det(A)\inv 0_n.$$

Then, using Theorem~\ref{T:det triangular} and Definition~\ref{D:Meadow} ($M_3$), we have
\begin{align*}
(I_n+\det(A)\inv\cdot 0_n)\inv&=\det(I_n+\det(A)\inv \cdot0_n)\inv\cdot \adj(I_n+\det(A)\inv\cdot 0_n)\\
&=(1+0\cdot \det(A)\inv )\inv\cdot (I_n+\det(A)\inv \cdot0_n)\\
&=(1+0\cdot \det(A)\inv )\cdot (I_n+\det(A)\inv\cdot 0_n)\\
&=I_n+\det(A)\inv\cdot 0_n,
\end{align*}
which concludes the proof.
\item Since $A\inv A=AA\inv=I_n+\det(A)\inv 0_n$, we have that $A\inv=AA\inv A\inv$. Then, using Proposition \ref{P: matrix inv} $(2)$ and $(4)$, we have
\begin{equation*}
\begin{split}
    (A\inv)\inv&=(AA\inv A\inv)\inv\\
    &=(A\inv)\inv(AA\inv)\inv\\
    &=(A\inv)\inv AA\inv\\
    &=(A\inv)\inv A\inv A\\
    &=(AA\inv)\inv A\\
    &=AA\inv A\\
    &=A+\det(A)\inv 0_n,
\end{split}
\end{equation*}
as we wanted.
\item Suppose that $k\ge\mathcal{Z}(A)$. Then, by Proposition~\ref{P: det linear +} and Proposition~\ref{P: adjoint linear +}, we have
\begin{align*}
(A+k\cdot 0_n)\inv&=\det(A+k\cdot0_n)\inv\cdot \adj(A+k\cdot 0_n)\\
&=(\det(A)+0\cdot k)\inv\cdot (\adj A + k \cdot 0_n)\\
&=\det(A)\inv\cdot (\adj A+k\cdot 0_n)\\
&=\det(A)\inv\cdot\adj A+\det(A)\inv\cdot 0_n\\
&=A\inv.
\end{align*}

The case $k=\det(A)\inv$ can be proved by applying Part ($5$) to $(A\inv)$ and using the equality $(k\inv)\inv=k+0\cdot k\inv$.
\end{asparaenum}
\end{proof}

\section{On the Algebraic Structure of $\mathcal{M}_n(M)$}
\label{S:Algebraicstructure}

In this final section we pay attention to the algebraic structure of the set $\mathcal{M}_n(M)$ of square matrices, of fixed order $n$, over a common meadow $M$. We show that the set of diagonal matrices forms a common meadow. We also find the generating sets $T_z$ of $\mathcal{M}_n(M)$, which surprisingly are larger than the rings $\mathcal{M}_n(M_z)$. Moreover, it is possible to define a map $\Psi_z:T_z\to\mathcal{M}_n(M_z)$, with homomorphism-like properties.  
We take advantage of the set $T_z$ and of the map $\Psi_z$ to show that some usual properties of the adjoint matrix are still valid in our context.
Additionally, we show that the set of products of 3 matrices of $T_z$ is equal to the set $\mathcal{M}_n(M_z)$.

Consider the set $$\mathcal{M}'_n(M)=\{A\in \mathcal{M}_n(M)\mid A\in\mathcal{M}_n(M_z)\text{ for some }z\in 0\cdot M\}.$$

It is straightforward to show that $\mathcal{M}'_n(M)$ is a skew meadow, i.e.\ a non\h{com}\-mu\-ta\-tive meadow (see \cite{Dias25} for more on skew meadows). So, given a matrix $A$ with entries in $M_z$ and a matrix $B$ with entries in $M_{ z'}$, for some zero-terms $z,z'$, the entries of their product $AB$ are in $M_{ z\cdot z'}$. 
However, we are interested in the set of matrices whose entries are not necessarily in the same ring, so the structure of $\mathcal{M}_n(M)$ requires further investigation. 

We start by showing that the set of matrices  $A\in\mathcal{M}_n(M_z)$, for some zero-term \(z\), satisfying  $0\cdot\det(A)=0\cdot\det(A)\inv$ equals $GL_n(M_z)$. 

\begin{proposition}
Let  $D_z=\{A\in\mathcal{M}_n(M_z):0\cdot\det(A)=0\cdot\det(A)\inv\}$. We have that $D_z= GL_n(M_z)$. Moreover, $D:=\bigcup_{z\in 0\cdot M}D_z=\bigcup_{z\in0\cdot M} GL_n(M_z)$ is a disjoint union. 
\end{proposition}

\begin{proof}
Let $z\in 0\cdot M$. Since $M_z$ is a unital
commutative ring with identity $1+0\cdot z$, we have that $A\in GL_n(M_z)$ if and only if $\det(A)\inv\in M_z$. Therefore, $0\cdot \det(A)=0\cdot \det(A)\inv$ and $D_z=GL_n(M_z)$. Moreover, we obtain that $D=\bigcup_{z\in0\cdot M} GL_n(M_z)$ is a disjoint union since $M_z\cap M_{z'}$ is disjoint for all $z,z'\in 0\cdot M$ such that $z\ne z'$.
\end{proof}

While the set of matrices with entries in a ring defines a ring, the set of matrices with entries over a common meadow does not define a common meadow. In particular, and as shown in Proposition~\ref{P:No_id}, there is no (true) identity matrix.
On the other hand, we can still think of diagonal matrices as elements of the common meadow.

We recall the notion of isomorphism of meadows (see \cite[Sec. 4]{Dias_Dinis23} for further discussion of homomorphisms and isomorphisms of common meadows).
\begin{definition}
Let $f:M\rightarrow N$ be a function. 
We say that $f$ is an \emph{homomorphism of common meadows} if $M,N$ are common meadows and for all $x,y\in M$
\begin{enumerate}
\item $f(x+y)=f(x)+f(y)$.
\item $f(x\cdot y)=f(x) \cdot f(y)$.
\item $f(1_M)=1_{N}$.        
\end{enumerate} 
An \emph{isomorphism of common meadows} is a bijective homomorphism of common meadows.
\end{definition}

Recall that the Kronecker delta $\delta_{ij}$ is defined by
\[
\delta_{ij}=
\begin{cases}
0, & {\text{if }}i\neq j, \\
1, & {\text{if }}i=j.
\end{cases}
\]

\begin{proposition}
Let $\mathcal{D}=\{A\in \mathcal{M}_n(M)\mid A_{ij}=\delta_{ij}A_{11}\}$ be the set of diagonal matrices over a common meadow $M$, then $\mathcal{D}$ is a common meadow. Additionally, there exists an isomorphism of common meadows between $\mathcal{D}$ and $M$ that preserves inverses.
\end{proposition}
\begin{proof}
Let $\varphi:M \to \mathcal{D}$ be defined by $\varphi(x)_{ij}= \delta_{ij}x$. 
Note that $\varphi(x)= x \cdot I_n$. It is straightforward to check that $\varphi$ is an isomorphism. Let us check that it preserves inverses.
Using Proposition~\ref{P: matrix inv} we derive
\[
\varphi(x)\inv= (x \cdot I_n)\inv= x\inv I_n= \varphi(x \inv).
\]
\end{proof}

Recall that $M=\bigsqcup_{z\in 0\cdot M} M_z$. Then $\mathcal{M}_n(M_z)$ is a matrix ring since $M_z$ is a ring. However, $\mathcal{M}_n(M)\neq \bigsqcup_{z\in 0\cdot M}\mathcal{M}_n(M_z)$. Indeed, in $\mathcal{M}_n(M)$ there are matrices with entries in different $M_z$'s. In fact, $\bigsqcup_{z\in 0\cdot M}\mathcal{M}_n(M_z)$ is not closed under the product. Additionally, if we take the set generated by sums and products of elements in $\bigsqcup_{z\in 0\cdot M}\mathcal{M}_n(M_z)$ we do not get all matrices, as shown in the following example.

\begin{exmp}
\label{E:Gen}
Let $A\in \mathcal{M}_n(M)$ be such that $A_{11}=0$, and ${A\notin \mathcal{M}_n(M_0)}$. Suppose that $A$ can be written in the form ${A= \sum_{i\in I}B^{i,1}\cdots B^{i,k_i}}$, where each \(B^{i,j}\) lies in  \(\mathcal{M}_n(M_{z_{i,j}})\) for some ${z_{i,j}\in 0\cdot M}$.

Note that
\[
A_{1,1}=0   =\sum_{i\in I}\sum B^{i,1}_{1,j_1}\dots B^{i,k_i}_{j_{k_i}-1,1}
\]
Since ${0   =\sum_{i\in I}\sum B^{i,1}_{1,j_1}\cdots B^{i,k_i}_{j_{k_i},2}}$, we must have ${B^{i,1}_{1,j_1}, \cdots ,B^{i,k_i}_{j_{k_i},2}\in M_0}$.
Also, we have that ${B^{i,j}\in \mathcal{M}_n(M_z)}$. Then ${B^{i,j}\in \mathcal{M}_n(M_0)}$, and so $A$ must also be in $\mathcal{M}_n(M_0)$. 
Hence we cannot generate all matrices over $M$ as linear combinations of products of elements in $\mathcal{M}_n(M_z)$.
\end{exmp}

In fact, the rings $\mathcal{M}_n(M_z)$ are generally \emph{too small} to describe the full set of matrices over $M$, in the sense that the rings $\mathcal{M}_n(M_z)$ do not generate $\mathcal{M}_n(M)$. Example~\ref{E:Gen} shows that the generators of $\mathcal{M}_n(M)$ should be something \emph{bigger} than the rings $\mathcal{M}_n(M_z)$. In fact, we need to extend the rings to the sets $T_z$, for some \({z \in 0 \cdot M}\), given by

$$T_z:=\{A \in \mathcal{M}_n(M): \mathcal{Z}(A)=z \}.$$

The following is a simple consequence of the definition of $T_z$ and shows that there is a certain analogy with what happens with common meadows, in the sense that being disjoint unions of rings, the rings are enough to generate the common meadow.

\begin{proposition}\label{P:TDecomp}
Let $ z \in 0\cdot M$. The set $T_z$ is closed under sums and products. Moreover, we have $\mathcal{M}_n(M)=\bigsqcup_{z\in 0\cdot M}T_z$.
\end{proposition} 

Note that $\mathcal{M}_n(M_z)\subseteq T_z$ and that, in general, this inclusion is proper. The two extreme cases are $(i)$ $z=0$, where in fact the inclusion becomes an equality, and $(ii)$ $z=\abf$ where the inclusion is always proper. In fact, $\mathcal{M}_n(M_\abf)$ consists solely of the square matrix of order $n$ whose entries are all equal to $\abf$.

Note that, for a zero-term $z$, we have  $A\in T_z$ if and only if $\det(A)\in M_z$. Then $\mathcal{M}_n(M)$ can be partitioned into the sets $T_z$, with $z$ ranging among all zero-terms. Since, for each $z$, the elements in $T_z$ have the determinant in the same ring, we can restrict the study of $\mathcal{M}_n(M)$ to the study of each $T_z$.

The set $T_z$ behaves similarly to the partition $M_z$ of a common meadow. 

\begin{definition}\label{D:zIdentity}
Let  $z\in 0\cdot M$. We call \emph{$z$-identity matrix} to the square matrix of order $n$ over $M$ defined by 
$$
I(z)_{ij}=
\begin{cases}
1+z, & i=j; \\
z, & i\neq j.
\end{cases}
$$
\end{definition}

Note that the $z$-identity matrix is a particular instance of a generalized identity matrix. 
The next result shows that the $z$-identity matrix is indeed a sort of identity and that the $z$-zero matrix is a sort of zero matrix.

\begin{proposition}
For all $A\in T_z$ we have 
\begin{enumerate}
\item $\forall i,j \left(0\cdot A_{ij}\geq z\right)$,
\item $I(z)A=A+z \cdot 0_n=A\cdot I(z)$ 
\item $I(z)\bigl(I(z)A\bigr)=I(z)A$
\item $z \cdot 0_n \cdot A=z \cdot 0_n=A\cdot z \cdot 0_n$.
\end{enumerate}
\end{proposition}

The set $T_z$ may fail to be a ring because it may not have a neutral element for addition. Note however, that the set $T_z$ is a ring if and only if $z=0$. 

The sets $T_z$ and $\mathcal{M}_n(M_z)$ are related by the existence of a map between respecting the operations.

Given some $z\in 0\cdot M$ we may define

\begin{align*}
\Psi_z:T_z&\to \mathcal{M}_n(M_z)\\
A&\mapsto A+z\cdot 0_n
\end{align*}
It is straightforward to check that the map $\Psi_z$ is an homomorphism of the corresponding additive  and multiplicative monoids. 

\begin{proposition}
The map $\Psi_z:T_z\to \mathcal{M}_n(M_z)$ has the following properties
\begin{enumerate}
    \item $\Psi_z(x+y)=\Psi_z(x)+\Psi_z(y)$
    \item $\Psi_z(z\cdot 0_n)=z\cdot 0_n$
    \item $\Psi_z(x\cdot y)=\Psi_z(x)\cdot \Psi_z(y)$
    \item $\Psi_z\bigl(I(z)\bigr)=I(z)$
\end{enumerate}
Furthermore, $\Psi_z$ is the left-inverse of the inclusion $\iota:\mathcal{M}_n(M_z) \to T_z$.
\end{proposition}

Note that $\Psi_z(A)=A$ if and only if $A \in \mathcal{M}_n(M_z)$.

\begin{proposition}\label{P:psi det adj}
Let $z\in 0\cdot M$ and  $A\in T_z$. Then,
\begin{enumerate}
\item $\det \bigl(\Psi_z(A) \bigr)=\det(A)$;
\item $\Psi_z(\adj A)=\adj\bigl(\Psi_z(A)\bigr)$;
\item $\Psi_z(A)\inv=\Psi_{\mathcal{Z}(A\inv)}(A\inv)=A\inv$. 
\end{enumerate}
\end{proposition}
\begin{proof}
\begin{asparaenum}
\item By Proposition~\ref{P: det linear +} and Corollary~\ref{C:determid} ($4$) we have
\begin{align*}
\det(\Psi_z(A))&=\det(A+z\cdot 0_n)\\
    &=\det(A)+\det(z\cdot 0_n)\\
    &=\det(A)+0\cdot z\\
    &=\det(A)+\mathcal{Z}(A)\\
    &=\det(A),
\end{align*}
as we wanted.
\item By Proposition~\ref{P:zero adjoint} and Proposition~\ref{P: adjoint linear +} ($1$) and $(4)$ we have that
\begin{align*}
\adj\bigl(\Psi_z(A)\bigr)&=\adj(A+z\cdot 0_n)\\
    &=\adj A +\adj(z\cdot 0_n)\\
    &=\adj A +z\cdot 0_n\\
    &=\Psi_z(\adj A),
\end{align*}
as we wanted.
\item Consequence of Proposition~\ref{P: matrix inv} ($6$) with $k=z$. \qedhere
\end{asparaenum}
\end{proof}

We will take advantage of the map $\Psi_z$ to show the remaining properties of the adjoint matrix, but first we need the following preliminary result.

\begin{lemma}\label{L:adjinMz}
Let $A$ be a square matrix of order $n$ over $M$. Then 
\[
\adj(\adj A)\in\mathcal{M}_n(M_z).
\]
\end{lemma}

\begin{proof}
We will use the injection $\hat{p}: \{1,\ldots,n-1\} \to \{1,\ldots,n\} $ defined in the proof of Theorem~\ref{P:adjoint_of_the_product}.

By Lemma~\ref{L:zero poly}, we have that ${0\cdot\adj(\adj A)_{ij}\ge 0 \cdot \det(A)}$. Now, let ${i,j \in \{1,\dots,n\}}$. Then
\begin{align*}
0 \cdot \adj(\adj A)_{ij} &= 0 \cdot (-1)^{i+j}\det\bigl((\adj A)'(j,i)\bigr) \\
&=0\cdot \sum_{\sigma \in \Sym(n-1)} \sgn(\sigma) \prod_{k=1}^{n-1} (\adj A)_{ \hat{j}(k), \hat{i}(\sigma(k))}\\
&=0\cdot \prod_{\sigma \in \Sym(n-1)} \prod_{k=1}^{n-1} \det\bigl(A'\bigl(\hat{i}(\sigma(k)),\hat{j}(k)\bigr)\bigr).
\end{align*}
Clearly, all the entries $\det\bigl(A'(k,h)\bigr)$ with $(k,h)\ne(i,j)$ appear in the zero\h{term} when all permutations are considered. By  Proposition~\ref{P:calc}, we have
\[
0\cdot\adj(\adj A)=0\cdot \prod_{\substack{1 \le k,h \le n \\ (k,h)\ne (i,j)}} \det\bigl(A'(k,h)\bigr).
\]

Let \({m: \{0,1,\ldots,n+1\} \to \{1,\ldots,n\} }\) be defined by
\[
m(x) =
\begin{cases}
x, & \text{if } 1\leq x\leq n; \\
1, & \text{if } x = n+1; \\
n, & \text{if } x = 0.
\end{cases}
\] 

To show that all the entries of $A$ appear, it is sufficient to consider the four entries $\bigl(m(j\pm1),m(i\pm1)\bigr)$ of the adjoint of $A$. Clearly, $\det\bigl(A'(m(i+1),m(j+1))\bigl)$ and $\det\bigl(A'(m(i+1),m(j-1))\bigr)$ contain all the entries of $A$ that are not in the row $m(i+1)$, and this row is contained in both $\det\bigl(A'(m(i-1),m(j+1))\bigr)$ and $\det\bigl(A'(m(i-1),m(j-1))\bigr)$. Therefore, $0\cdot\adj(\adj A)_{ij}=0\cdot\det(A)$, for all $i,j$, which proves $\adj(\adj A)\in\mathcal{M}_n(M_z)$. 
\end{proof}

\begin{proposition}
\label{P:detadj}
Let $A$ be a square matrix of order $n$ over $M$. Then 
\begin{enumerate}
\item $\det(\adj A)=\det(A)^{n-1}$.
\item $\adj(\adj A)=\det(A)^{n-2}A.$
\end{enumerate}
\end{proposition}
\begin{proof}
In both cases, by Proposition~\ref{P:TDecomp}, we may assume that $A\in T_{z}$ for some $z \in M$.
\begin{asparaenum}
\item  Since $M_z$ is a commutative ring with identity, we have that 
\[
\det\bigl(\adj(\Psi_z(A))\bigr)=\det\bigl(\Psi_z(A)\bigr)^{n-1}.
\]
Then, by Proposition~\ref{P:psi det adj},
\begin{align*}
    \det(\adj A)&=\det\bigl(\Psi_z(\adj A)\bigr)\\
    &=\det\bigl(\adj(\Psi_z(A))\bigr)\\
    &=\det\bigl(\Psi_z(A)\bigr)^{n-1}\\
    &=\det(A)^{n-1}.\qedhere
\end{align*} 
\item  By Lemma~\ref{L:adjinMz} we know that $\adj(\adj A)\in\mathcal{M}_n(M_z)$. Since $M_z$ is a commutative ring with identity, we have that 
\[
\adj\bigl(\adj(\Psi_z(A))\bigr)=\det\bigl(\Psi_z(A)\bigr)^{n-2}\Psi_z(A)
\]
Then, by Proposition~\ref{P:psi det adj}, \begin{align*}
\adj\bigl(\adj(A)\bigr) &= \Psi_z\bigl(\adj(\adj A)\bigr)\\
    &=\adj\bigl(\Psi_z(\adj A)\bigr)\\
    &=\adj\bigl(\adj(\Psi_z(A))\bigr)\\
    &=\det\bigl(\Psi_z(A)\bigr)^{n-2}\Psi_z(A)\\
    &=\det(A)^{n-2}(A+z\cdot 0_n)\\
    &=\det(A)^{n-2}A. \qedhere
\end{align*}
\end{asparaenum}
\end{proof}

We show that the set of products of 3 matrices of $T_z$ is equal to the set $\mathcal{M}_n(M_z)$.

\begin{theorem}
\label{P:TzMz}
Let $ z \in 0\cdot M$, then 
\[
\{ABC \colon A,B,C \in T_z \} = \mathcal{M}_n(M_z).
\]
\end{theorem}
\begin{proof}
Let $A,B,C\in T_z$. Let us start by seeing that $ABC\in \mathcal{M}_n(M_z)$. For each $i,j$ we have that
\begin{align*}
0\cdot(ABC)_{ij} &= 0 \cdot \sum_{1\leq k,t\leq n} A_{it}B_{tk}C_{kj} \\ 
&=0\cdot\sum_{1\leq k,t\leq n}B_{tk} + 0 \cdot \sum_{1\leq k,t\leq n}A_{it}C_{kj} \\
&=0\cdot\prod_{1\leq k,t\leq n}B_{tk} + 0 \cdot \sum_{1\leq k,t\leq n} A_{it}C_{kj} \\
&=\mathcal{Z}(B) +0\cdot\sum_{1\leq k,t\leq n}A_{it}C_{kj}=\mathcal{Z}(B),
\end{align*}
where the last equality comes from the fact that for all that for all $i,j$ we have $A_{ij}\geq \mathcal{Z}(A)=\mathcal{Z}(B)$. We conclude that $ABC\in \mathcal{M}_n(M_z)$, yielding the first inclusion.

For the converse, take $A\in\mathcal{M}_n(M_z)$ and let $I(z)$ be the matrix defined in Definition~\ref{D:zIdentity}. With a simple calculation one sees that $A=A \times I(z) \times I(z)$, yielding the second inclusion.
\end{proof} 

If a set \({X \subset \mathcal{M}_n(M)}\) is closed under multiplication, then by Proposition~\ref{P:TzMz} it must intersect $\mathcal{M}_n(M_z)$, for some $z$. In particular, if $X$ is also closed under addition opposites, then \({z \cdot 0_n \in X}\).

\begin{corollary}
\label{L:Idemp}
Let $E \in \mathcal{M}_n(M)$ be an idempotent matrix. Then $E\in \mathcal{M}_n(M_z)$ for some $z\in 0\cdot M$.
\end{corollary}
\begin{proof}
By Theorem~\ref{P:TzMz} we have that $E^3\in \mathcal{M}_n(M_z)$ for some $z\in 0\cdot M$. Then, since $E$ is idempotent we have that $E^3=E$, and so $E\in \mathcal{M}_n(M_z)$.
\end{proof}
\subsection*{Acknowledgments}
The first three authors acknowledge the support of FCT - Funda\c{c}\~ao para a Ci\^{e}ncia e Tecnologia under the project UID/04674/2025, and the research center CIMA -- Centro de Investigação em Matemática e Aplicações. 
\subsection*{Declaration of generative AI use}
No generative AI tools were used in this manuscript.

\bibliographystyle{amsalpha}
\bibliography{References}
\end{document}